\documentclass[12pt]{amsart}
\usepackage[hmargin=1in,vmargin=1.25in]{geometry}
\usepackage{amssymb,mathtools}
\usepackage[mathscr]{euscript}
\usepackage{bm,xcolor}
\usepackage[pdfencoding=auto,psdextra,colorlinks=true,
  linkcolor=blue!55!black,citecolor=blue!55!black,urlcolor=blue!55!black]{hyperref}
\numberwithin{equation}{section}
\newtheorem{thm}{Theorem}[section]
\newtheorem{prop}[thm]{Proposition}
\newtheorem{lem}[thm]{Lemma}
\newtheorem{cor}[thm]{Corollary}
\newtheorem{claim}{Claim}{\bf}{\it}
\newtheorem{fthm}{Theorem}{\bf}{\it}
\newtheorem{fcor}[fthm]{Corollary}{\bf}{\it}

\theoremstyle{definition}
\newtheorem{defn}[thm]{Definition}

\theoremstyle{remark}
\newtheorem{rem}[thm]{Remark}

\DeclareMathOperator{\Hom}{Hom}
\DeclareMathOperator{\Ext}{Ext}
\DeclareMathOperator{\ext}{ext}
\DeclareMathOperator{\cend}{end}
\DeclareMathOperator{\End}{End}
\DeclareMathOperator{\GL}{\mathop{GL}}
\DeclareMathOperator{\SL}{\mathop{SL}}
\DeclareMathOperator*{\gch}{\mathrm{gch}}
\DeclareMathOperator*{\gdim}{\mathrm{gdim}}
\DeclareMathOperator{\Res}{Res}
\DeclareMathOperator{\ch}{ch}
\DeclareMathOperator{\Ind}{Ind}
\DeclareMathOperator{\Id}{Id}
\DeclareMathOperator{\SW}{\mathsf{SW}}
\DeclareMathOperator{\WS}{\mathsf{WS}}
\DeclareMathOperator{\diag}{\mathrm{diag}}

\newcommand{\gmod}{\mathchar`-\mathsf{gmod}}
\newcommand{\gMod}{\mathchar`-\mathsf{gMod}}
\newcommand{\al}{\alpha}
\newcommand{\C}{{\mathbb C}}
\newcommand{\cC}{{\mathscr C}}
\newcommand{\cO}{{\mathcal O}}
\newcommand{\la}{\lambda}
\newcommand{\La}{\Lambda}
\newcommand{\Tr}{\mathrm{Tr}}
\newcommand{\Sym}{\mathfrak{S}}
\newcommand{\sk}{{\mathtt s}^{(k)}}
\newcommand{\g}{\mathfrak{g}}
\newcommand{\gb}{\mathfrak{b}}
\newcommand{\gn}{\mathfrak{n}}
\newcommand{\bv}{\mathbf{v}}
\newcommand{\op}{\mathrm{op}}
\newcommand{\gq}{\mathfrak{q}}
\renewcommand{\P}{\mathbb{P}}
\newcommand{\Par}{\mathtt{Par}}
\newcommand{\sX}{\mathscr{X}}
\newcommand{\ssc}{\mathsf{s}}
\newcommand{\ws}{\widetilde{s}}
\newcommand{\sP}{\mathsf{P}}
\newcommand{\Q}{\mathbb{Q}}
\newcommand{\bW}{\mathbb{W}}
\newcommand{\Z}{\mathbb{Z}}
\newcommand{\Gm}{\mathbb G_m}

\DeclareMathOperator{\Tor}{Tor}

\begin{document}
\title{$k$-Schur positivity of modified Macdonald polynomials}
\author{Syu Kato}
\address{Department of Mathematics, Kyoto University, Oiwake Kita-Shirakawa Sakyo Kyoto 606-8502 JAPAN}
\email{syuchan@math.kyoto-u.ac.jp}
\date{\today}


\begin{abstract}
In her doctoral thesis, written under the supervision of Mark Haiman,
Li-Chung Chen proposed a representation-theoretic approach to the
$k$-Schur positivity of modified Macdonald polynomials. We prove that the graded
Frobenius characteristic of every module in Chen's category
$\mathcal M_m^{(k)}$ has a nonnegative $k$-Schur expansion.
Applying this result to the Garsia--Haiman modules yields $k$-Schur positivity
of modified Macdonald polynomials in Chen's formulation.
We also prove coproduct positivity for $k$-Schur functions.

We give an explicit tensor realization of graded modules that pair
diagonally under Ext with the graded duals of the Chen--Haiman modules.
We establish this orthogonality by a geometric calculation on flag
varieties. The graded characters
of the Chen--Haiman modules are $k$-Schur functions.
Using this pairing, we express the expansion
coefficients, up to grading shifts, as graded dimensions of Hom
spaces. This formula makes their nonnegativity explicit.
\end{abstract}

\maketitle

\section*{Introduction}

The Schur coefficients of the modified Macdonald polynomials lie in
$\Z_{\ge0}[q,t]$ by Haiman's positivity theorem~\cite[Theorem~3.2]{Hai01}.
Lapointe, Lascoux, and Morse introduced $k$-Schur functions to study
a refinement of this positivity question~\cite{LLM03}.
These functions are indexed by partitions whose largest part is at most $k$.

Chen proposed a module-theoretic explanation for this
refinement~\cite[Section~5.1]{Che10}. In her framework, $k$-Schur functions
are the graded characters of a distinguished family of modules.
By additivity of characters, a filtration with grading shifts of these
modules as successive quotients would give nonnegative expansion
coefficients. We prove character positivity for every module in Chen's
category. We also deduce coproduct positivity for $k$-Schur functions.

Fix positive integers $m$ and $k$, and let $\Par_m^{(k)}$ be the set of
partitions $\la$ of $m$ with $\la_1\le k$. We work with the graded
skew group algebra
\[
 A_m=\C\Sym_m\ltimes\C[X_1,\ldots,X_m].
\]
The symmetric group permutes the polynomial variables, each of which
has degree one.
For a partition $\nu$ of $m$, let $L_\nu$ be the corresponding simple
$\C\Sym_m$-module, viewed as an $A_m$-module in degree zero.
Chen's category $\mathcal M_m^{(k)}$ consists of the finite-dimensional
graded $A_m$-modules $M$ satisfying
\[
 \ext^\bullet_{A_m}(M,L_\nu)=0\qquad(\nu_1>k).
\]
Here $\ext^\bullet$ includes all internal degrees, and we write
$\hom_{A_m}=\ext^0_{A_m}$. The internal grading corresponds to
the rotation grading in~\cite{Kat23a}.

By~\cite[Theorems~4.4 and~11.2(1)]{Kat25av4}, for each $\la\in\Par_m^{(k)}$
the Chen--Haiman module $\ssc_\la^{(k)}$ belongs to $\mathcal M_m^{(k)}$
and has graded Frobenius characteristic $s_\la^{(k)}$, the $k$-Schur
function in the convention of~\cite{BMPS}.
Every $M\in\mathcal M_m^{(k)}$ has a finite
resolution~\cite[Lemma~9.1]{Kat25av4}
\[
 0\longrightarrow Q_r\longrightarrow\cdots\longrightarrow Q_0
 \longrightarrow M\longrightarrow0
\]
in which each $Q_j$ admits a filtration by grading shifts of the
Chen--Haiman modules. Write $\gch M$ for the graded Frobenius
characteristic of $M$, with $q$ recording the internal degree.
The character of each $Q_j$ is a nonnegative combination of
$k$-Schur functions.
The resolution, however, expresses $\gch M$ as an alternating sum
of these characters.

To determine the coefficients of $\gch M$, we construct modules
that pair diagonally under Ext with the graded duals of the
Chen--Haiman modules. The pairing makes graded Hom exact on the
sign twist of the resolution. We can then read off the coefficients
as graded dimensions of Hom spaces, up to grading shifts.

\begin{fthm}\label{fthm:dual}
For each $\la\in\Par_m^{(k)}$, there is a graded $A_m$-module
$\mathsf S_\la^{(k)}$ such that
\begin{equation}\label{eqn:fdual}
 \ext^i_{A_m}\bigl(\mathsf S_\la^{(k)},(\ssc_\mu^{(k)})^\vee\bigr)
 \cong\C^{\delta_{i,0}\delta_{\la,\mu}}
 \qquad(\mu\in\Par_m^{(k)},\ i\ge0).
\end{equation}
The copy of $\C$ for $i=0$ and $\la=\mu$ lies in internal degree zero.
Here $(-)^\vee$ denotes the graded dual. We also have
$\ext^\bullet_{A_m}(\mathsf S_\la^{(k)},L_\nu)=0$ for $\nu_1>k$.
\end{fthm}

The construction of $\mathsf S_\la^{(k)}$ and the proof of
Theorem~\ref{fthm:dual} proceed in six steps.
\medskip

\begin{enumerate}
\item \textbf{Extension of the current-algebra action} (Section~2).
Let $G=\GL(n,\C)$ with Lie algebra $\g$, and let $B$ be the
upper triangular Borel subgroup of $G$. For a subspace $\gq\subseteq\g$
stable under conjugation by $B$, we define a current-algebra action
on sections of line bundles over $G\times^B\gq$. The defining vector
fields vary the $G$-coordinate and leave the fiber coordinate fixed. On the
cotangent subbundles used to realize Catalan functions~\cite{Kat23a}, the action
agrees with the differentiated loop-group action.

\item \textbf{The algebra $E_{m,n}$} (Section~3).
Put $V=\C^n$. The algebra $E_{m,n}$ consists of $G$-equivariant
polynomial maps $\g\to\End(V^{\otimes m})$, with pointwise
composition. Sending a graded $G$-equivariant $\C[\g]$-module $M$
to $(M\otimes_\C V^{\otimes m})^G$ defines an exact functor $F^-$
to graded $E_{m,n}$-modules. To compare the resulting modules for
different values of $n$, we use the surjections
\[
 E_{m,\infty}=A_m\otimes_\C\C[u_1,u_2,\ldots]
 \overset{\Xi_n}{\twoheadrightarrow}
 E_{m,n}=\bigl(\End(V^{\otimes m})\otimes_\C\C[\g]\bigr)^G .
\]
The symmetric group permutes the tensor factors. At a matrix $\xi$,
the generator $X_i$ acts by $\xi$ on the $i$-th tensor component
and the central generator $u_r$ gives the trace $\Tr(\xi^r)$.
We write $J=\C[u_1,u_2,\ldots]$, with $\deg u_r=r$.
The map $\Xi_n$ is an isomorphism in degrees at most $d$ when
$n\ge m+d$.

\item \textbf{The graded $A_m$-module $\mathsf S^{(k)}_\la$} (Section~4).
Set $h(i)=i+k+1-\la_i$, padding $\la$ by zeros. On
$V_\infty=\bigoplus_{i\ge1}\C e_i$, the bounce operator sends $e_i$
to $e_{h(i)}$. We let $X_j$ act by this operator on the $j$-th
tensor component of $V_\infty^{\otimes m}$. The module
$\mathsf S_\la^{(k)}$ is generated
by the highest-weight space of weight $\la$ in $(\C^m)^{\otimes m}$,
embedded using the first $m$ basis vectors and placed in degree zero.
The finite-size model uses matrices whose entries in column $i$
vanish below row $h(i)$. These matrices form the fiber over $B$ of
a Hessenberg-type linear subbundle of $X\times\g$, where $X=G/B$.

\item \textbf{A description of projective complexes} (Section~5).
We twist the Koszul resolution of the Hessenberg-type subbundle in Step~3 by the
pullback of $\cO_X(\la)$. We represent its derived global sections
by a bounded complex and apply $F^-$ to obtain a minimal complex of
projective $E_{m,n}$-modules. By the Borel--Weil--Bott theorem,
the projective summands are indexed by $k$-bounded partitions.

\item \textbf{Geometric computation of the intersection pairing}
(Section~6).
We realize the pairing of the projective complex with the right
Chen--Haiman module as invariant hypercohomology on a vector bundle
over a product of flag varieties. Localization reduces the calculation
to the inverse image of the open diagonal orbit. When the two
partition labels agree, the cohomology is one-dimensional and
concentrated in cohomological and internal degree zero. Otherwise
it vanishes.

\item \textbf{The main theorem and its proof} (Section~7).
Suppose the highest nonzero term of the projective complex lies
in positive cohomological degree. By minimality, pairing with a
suitable right Chen--Haiman module detects a summand of that term,
contradicting the vanishing in Step~5. Thus the complex resolves
the $F^-$-image of the global sections of the pullback of
$\cO_X(\la)$ to the Hessenberg bundle. Comparing the matrix action
on each tensor component with the bounce operator gives a surjection
from $\mathsf S_\la^{(k)}\otimes J$ onto this image.
The surjection is an isomorphism through internal degree $d$ when
$n>m$ and $n\ge m+(k+2)d$. Together with $\Xi_n$, it gives a
degreewise comparison of the finite-size and stable bar complexes,
which yields the Ext formula~\eqref{eqn:fdual}.
\end{enumerate}

Applying this pairing to the sign twists of the filtered resolutions
gives the following positivity result.

\begin{fcor}\label{fcor:exp}
For every $M\in\mathcal M_m^{(k)}$,
\[
 \gch M\in
 \sum_{\mu\in\Par_m^{(k)}}\Z_{\ge0}[q^{\pm1}]\,s_\mu^{(k)}.
\]
If $M$ is concentrated in nonnegative degrees, the coefficients lie in
$\Z_{\ge0}[q]$.
\end{fcor}

Write $M^{\circledast}$ for the sign twist and $\mathsf q$ for the
shift raising internal degree by one. The $k$-conjugate $\la^{\omega_k}$
and the integer $d_k(\la)$, defined in Subsection~\ref{subsec:part},
enter through the duality formula
\[
 (\ssc_\la^{(k)})^{\circledast}
 \cong \mathsf q^{d_k(\la)}(\ssc_{\la^{\omega_k}}^{(k)})^\vee
\]
of~\cite[Corollary~4.15]{Kat25av4}. Formula~\eqref{eqn:one-factor-character}
gives the coefficient of
$s_{\la^{\omega_k}}^{(k)}$ in $\gch M$ as
\[
 q^{-d_k(\la)}\,\gdim\hom_{A_m}(\mathsf S_\la^{(k)},M^{\circledast}),
\]
where $\gdim$ denotes graded dimension.

For $k$-bounded $\la$, consider the sign twist of the Garsia--Haiman
module $\mathsf{GH}_\la$~\cite{GH93,Hai01}. Under the $Y$-action,
each component of fixed $X$-degree belongs to $\mathcal M_m^{(k)}$.
Applying character positivity to these components gives the following
formula, in which $q$ records the $Y$-degree and $t$ the $X$-degree.

\begin{fcor}[$k$-Schur positivity of modified Macdonald polynomials]\label{fcor:macdonald}
Let $\la\in\Par_m^{(k)}$. Write $\widetilde H_\la$ for the modified
Macdonald polynomial defined in~\cite[Section~2.1,~(3)]{Hai01}
from Macdonald's integral form $J_\la$~\cite[Chapter~VI, Section~8,
~(8.3)]{Mac95}. Then
\[
 \omega\widetilde H_\la(t,q)
 \in\sum_{\nu\in\Par_m^{(k)}}\Z_{\ge0}[q,t]\,s_\nu^{(k)},
\]
where $\omega$ sends the Schur function $s_\mu$ to $s_{\mu'}$.
\end{fcor}

This is Chen's formulation of the positivity statement~\cite{Che10}.
Remark~\ref{rem:ksch}(1) explains how this result relates to the
original conjecture of Lapointe, Lascoux, and Morse.
Part~(3) describes the cases previously proved in~\cite{Kat25av4}.

The coproduct corresponds to restriction to
$A_{m_1}\otimes_\C A_{m_2}$, with $A_0=\C$. Restriction preserves
the Ext vanishing on each factor~\cite[Lemma~5.1.5]{Che10}, so the
character theorem applies in two alphabets.

\begin{fcor}[Coproduct positivity of $k$-Schur functions]\label{fcor:coproduct}
Let $\la\in\Par_m^{(k)}$, and let $X$ and $Y$ be disjoint alphabets.
Use the constant $1$ as the $k$-Schur function of the empty partition.
The coproduct of $s^{(k)}_\la$ satisfies
\[
 s_\la^{(k)}(X+Y)
 \in
 \sum_{\substack{m_1+m_2=m\\
                 \mu\in\Par_{m_1}^{(k)},\ \nu\in\Par_{m_2}^{(k)}}}
 \Z_{\ge0}[q]\,s_\mu^{(k)}(X)s_\nu^{(k)}(Y).
\]
\end{fcor}

Induction gives the corresponding product formula from levels
$k$ and $\ell$ to level $k+\ell$, with coefficients in $\Z_{\ge0}[q]$.
Both positivity statements were conjectured
in~\cite[Sections~4.8--4.9]{LLMSSZ}.

In independent work, Bai, Guo, Su, and Xiong~\cite{BGSX26} prove
character positivity for all $k$-bounded $A_m$-modules.
By their Definition~2.5, a finitely generated graded $A_m$-module is
$k$-bounded if it admits a finite resolution whose terms are finite
direct sums of shifted projective covers of simple modules $L_\nu$
with $\nu_1\le k$. As one sees from a minimal graded projective
resolution, this is equivalent to the Ext vanishing condition
in the definition of $\mathcal M_m^{(k)}$.
Their Theorem~A includes Corollary~\ref{fcor:exp}
and expresses the $k$-Schur coefficients in terms of the ranks of
explicit operators on the graded pieces. They also prove the product
formula above (Theorem~D).
Their Theorem~C gives the counterpart of Corollary~\ref{fcor:macdonald}
for Macdonald polynomials in the normalization of~\cite[(6.3)]{BGSX26}.
Their Theorem~5.10 and Lemma~5.13 together yield an Ext orthogonality
relation analogous to~\eqref{eqn:fdual}.
The two papers share Chen's representation-theoretic framework and
give different constructions of the modules used to extract the
$k$-Schur coefficients.

\medskip\noindent\textbf{Organization of the paper.}
Section~\ref{sec:prelim} collects the preliminaries.
Sections~\ref{sec:ce}--\ref{sec:main} carry out the proof outlined above.
Section~\ref{sec:CH} proves the character theorem and derives product and
coproduct positivity for $k$-Schur functions. Section~\ref{sec:rMp} applies
the character theorem to modified Macdonald polynomials.

\section{Preparatory materials}\label{sec:prelim}

\subsection{Conventions}\label{subsec:conv}

We work over the field $\C$ of complex numbers. By an algebraic variety
we mean an integral, normal, separated scheme of finite type over $\C$.
All graded vector spaces are $\Z$-graded. For $M = \bigoplus_{i \in \Z} M_i$,
we define the graded dimension by
$$\gdim M := \sum_{i \in \Z} q^i \dim M_i.$$

The restricted (graded) dual of $M$ is $M^{\vee} := \bigoplus_{i \in \Z} ( M_i )^*$,
where $( M_i )^*$ has degree $-i$. If $M$ is finite-dimensional,
then $M^{\vee} = M^*$.

A graded algebra $E$ is a $\C$-algebra graded as a vector space so
that $E_i \cdot E_j \subset E_{i+j}$ for all $i,j\in \Z$.
Similarly, a graded Lie algebra $\mathfrak e=\bigoplus_i\mathfrak e_i$
satisfies $[\mathfrak e_i,\mathfrak e_j]\subset\mathfrak e_{i+j}$.
This grading induces a grading on $U(\mathfrak e)$.
A graded $E$-module $M = \oplus_{i \in \Z} M_i$ satisfies
$E_i \cdot M_j \subset M_{i+j}$ for all $i,j\in \Z$.

We write $E\mathchar`-\mathsf{gMod}$ for the category of graded $E$-modules and $E\gmod$
for its full subcategory of finitely generated modules.
The mutually inverse grading shifts $\mathsf q$ and $\mathsf q^{-1}$
act on both categories by
$$\left( \mathsf{q} ( M ) \right) _i = M_{i-1}, \quad \text{and} \quad \left( \mathsf{q}^{-1} ( M ) \right)_i = M_{i+1} \qquad (i \in \Z).$$

For an abelian category $\cC$ with grading shift $\mathsf q$, we set
\[
 \ext^i_{\cC}(M,N):=\bigoplus_{d\in\Z}\Ext^i_{\cC}(\mathsf q^d M,N),
 \qquad \hom_{\cC}(M,N):=\ext^0_{\cC}(M,N).
\]
The summand indexed by $d$ has internal degree $d$.
For $\cC=E\gMod$ we write $\ext^i_E$ and $\hom_E$,
and we set $\cend_E(M):=\hom_E(M,M)$.
We may omit grading shifts when their precise values are immaterial.

A filtration of a graded module $M$ by a family of graded modules
$\{Z_\la\}_\la$ is an increasing exhaustive filtration
$0=F_0M\subset F_1M\subset\cdots$ by graded submodules
such that $\bigoplus_{i\ge0}F_{i+1}M/F_iM$ is a direct sum of
grading shifts of the $Z_\la$. The filtration is finite if $F_iM=M$
for some $i$.

\subsection{Partitions and symmetric functions}\label{subsec:part}

Standard references for this subsection include~\cite{Mac95,LLM03,LM05}.

For a nonnegative integer $m$, a partition $\la$ of $m$ is a
nonincreasing sequence of nonnegative integers
$$\la = ( \la_1, \la_2,\la_3,\ldots),\quad \la_1 \ge \la_2 \ge \la_3 \ge \cdots$$
such that $\sum_{i \ge 1} \la_i = m$. We call $m$ the size of $\la$
and denote it by $|\la|$. The length of $\la$ is
$\ell ( \la ) := \max \bigl(\{ i \mid \la_i > 0 \}\cup\{0\}\bigr)$.
Let $\Par_m$ be the set of partitions of $m$. For $\la \in \Par_m$,
the conjugate partition $\la' \in \Par_m$ is defined by
$$( \la' )_i := \# \{ j \mid \la_j \ge i \}.$$
Set $\Par := \bigsqcup_{m \ge 0} \Par_m$. A pair $(x,y) \in ( \Z_{\ge 0} )^2$
is a box of $\la \in \Par$ if and only if $0 \le x < \la_{y+1}$.
The hook length at $(x,y)$ is
$$\la_{y+1} - x + (\la')_{x+1} - y - 1.$$
For a positive integer $r$, a partition $\la \in \Par$ is an $r$-core
if none of its boxes has hook length $r$.

Let ${\bm \La}_q$ be the ring of symmetric functions over $\Q(\!(q)\!)$,
with Schur basis $\{\ws_\la\}_{\la\in\Par}$.
In the Introduction we wrote $s_\la$ and $s_\la^{(k)}$ for $\ws_\la$ and $\ws_\la^{(k)}$.

For an integer $k>0$, a partition $\la$ is called $k$-bounded if $\la_1\le k$.
We write $\Par_m^{(k)}$ for the set of $k$-bounded partitions of $m$.

For $\la\in\Par_m^{(k)}$, let $\kappa$ be the unique $(k+1)$-core
whose $i$-th row contains exactly $\la_i$ boxes of hook length at most $k$.
Set $d_k(\la)=|\kappa|-m$. The \emph{$k$-conjugate} $\la^{\omega_k}$ is
obtained by counting the boxes of hook length at most $k$ in each row
of $\kappa'$. This defines an involution on $\Par_m^{(k)}$ and
$d_k(\la^{\omega_k})=d_k(\la)$
\cite[Section~1.2]{Kat25av4}.

\subsection{Algebraic groups and root systems}\label{subsec:roots}

For background, see~\cite{CG97,Kum02}.

Let $n \in \Z_{>0}$ and $m \in \Z_{\ge 0}$. Set $G := \GL (n,\C)$
and call $n$ its size. Let $V=\C^n$ be the standard representation
of $G$, with standard basis $e_1,\ldots,e_n$. We denote the diagonal
torus by $T$ and the upper and lower triangular Borel subgroups by
$B$ and $B^-$, respectively. We use the corresponding Fraktur letters
for Lie algebras (e.g., $\g = \mathrm{Lie} \, G, \mathfrak t = \mathrm{Lie} \, T,\ldots$).
Set
$\g_\circ := \mathfrak{sl} (n,\C) \subset \g$ and define
\begin{eqnarray*}
\g [z] & := & \C \mathrm{Id} \oplus ( \g_\circ \otimes \C [z] ) \subset \mathfrak{gl} (n,\C [z])\quad \text{and}\\
G [\![z]\!] & := & ( \C^{\times} \mathrm{Id} ) \cdot \SL (n, \C [\![z]\!] ) \subset \GL (n, \C [\![z]\!] ).
\end{eqnarray*}

Here $\mathfrak t \subset \g[z]$ and $T \subset G[\![z]\!]$.
The Lie algebra $\g[z]$ is $\Z$-graded, with $\g_\circ \otimes z^s$
in degree $s$. All positive-degree terms are traceless.
We write $\widehat{G}[\![z]\!] := \Gm \ltimes G[\![z]\!]$, where
$\Gm$ acts on $G[\![z]\!]$ by loop rotation, that is, by dilating $z$.
When the size matters, we indicate it by a subscript, as in
$G_n = G = \GL(n,\C)$, $\g_n[z] = \g[z]$, and $G_n[\![z]\!] = G[\![z]\!]$.

We fix the primitive characters $\epsilon_1,\ldots,\epsilon_n$ of $T$, where each $\epsilon_i$ extracts the $i$-th diagonal entry. We set
\[
 \sP:=\bigoplus_{i=1}^n\Z\epsilon_i,\qquad
 \sP^+:=\{\la\in\sP\mid \la_1\ge\cdots\ge\la_n\},\qquad
 \Par(n):=\{\la\in\sP^+\mid\la_n\ge0\}.
\]
Here we write $\la=\sum_i\la_i\epsilon_i=(\la_1,\ldots,\la_n)$
and $|\la|=\sum_i\la_i$. The symmetric group $\Sym_n$ permutes the
$\epsilon_i$ and preserves the pairing
$\langle\epsilon_i,\epsilon_j\rangle=\delta_{ij}$ on $\sP$.

We identify the dominant polynomial weights $\Par(n)$ with partitions
of length at most $n$ by padding with zeros. Write
\[
 \Par_m(n):=\Par_m\cap\Par(n),\qquad
 \Par_m^{(k)}(n):=\Par_m^{(k)}\cap\Par(n).
\]
When $n\ge m$, we may omit $(n)$ from these two sets.

We set $\varpi_i:=\sum_{j=1}^i\epsilon_j$ for $1\le i\le n$,
$\al_{ij}:=\epsilon_i-\epsilon_j$ for $1\le i,j\le n$, and
\[
 \Delta^+:=\{\al_{ij}\mid 1\le i<j\le n\}.
\]
The simple roots are $\al_{i,i+1}$ for $1\le i<n$.
Define $\rho = (n,n-1,\ldots,1) \in \Par(n)$.

For $1 \le i, j \le n$, let $E_{ij} \in \g$ be the matrix unit of
$T$-weight $\al_{ij}$. Set
$\gn := \bigoplus_{1\le i<j\le n}\C E_{ij}=[\gb,\gb]$.
We define the dominance order $\le$ on $\sP$ by
$$\la \le \mu \qquad \Leftrightarrow \qquad \mu \in \la + \sum_{\beta \in \Delta^+} \Z_{\ge 0} \beta.$$

Comparable weights have the same size. For $n\ge m$, this order
restricts to the usual dominance order on $\Par_m$.

\begin{lem}[{\cite[Lemma~1.5]{Kat25av4}}]\label{lem:interval}
Let $\la,\mu\in\sP^+$ with $\la\ge\mu$.
If $\la\in\Par(n)$, then $\mu\in\Par(n)$.
If $\la\in\Par_m^{(k)}(n)$ and $\mu\in\Par_m(n)$, then
$\mu\in\Par_m^{(k)}(n)$.
\end{lem}

Write $X=G/B$ and $X^\op=G/B^-$ for the flag variety and the opposite
flag variety, respectively. For $\la\in\sP$, let $\cO_X(\la)$ and
$\cO_{X^\op}(\la)$ be the sheaves of sections of the line bundles
$G\times^B\C_{-\la}$ and $G\times^{B^-}\C_\la$, respectively.

For $\la\in\sP^+$, set $V_\la:=H^0(X,\cO_X(\la))^*$.
We call $V_\la^*$ a polynomial representation when $\la\in\Par(n)$.
Indeed, with the convention that the weight $-\mu$ contributes
$e^\mu$ to the character, we have
\begin{equation}\label{eqn:trmap}
 \ch V_\la^*
 =\sum_{\mu\in\sP} e^\mu\dim\Hom_T(\C_{-\mu},V_\la^*)
 =\ws_\la(e^{\epsilon_1},\ldots,e^{\epsilon_n})
 \qquad(\la\in\Par(n)).
\end{equation}

The modules $\{V_\la\}_{\la \in \sP^+}$ form a complete set of
representatives of the isomorphism classes of irreducible
finite-dimensional rational $G$-modules. Each $V_\la$ has a unique
$B$-eigenline, of $T$-weight $\la$. By differentiation, the same
family gives a complete set of representatives for the irreducible
finite-dimensional $\g$-modules whose $\mathfrak t$-weights integrate
to characters of $T$, or equivalently, lie in $\sP$.

For a rational graded $G$-module $V$, we define its polynomial part by
\[
V^{\mathtt{pol}} := \bigoplus_{\la \in \Par(n)} V_\la^* \boxtimes \hom_G ( V_\la^*, V ).
\]

For $\la\in\sP^+$ we have $V_\la^*\cong V_{-w_0\la}$,
where $w_0\in\Sym_n$ is the longest element.

\subsection{The algebra $A$ and its representations}\label{subsec:Amod}

For $m=0$, set $A_0=\C$ and $P_\varnothing=L_\varnothing=\C$
in degree zero. Now fix $m>0$ and define
\[
A=A_m=\C\Sym_m\ltimes \C[X_1,\ldots,X_m],
\]
where the relations are
\[
X_iX_j=X_jX_i,\qquad wX_i=X_{w(i)}w
\quad (1\le i,j\le m,\; w\in \Sym_m).
\]

By adjoining another set of variables $Y_1,\ldots,Y_m$, we define a larger algebra
\[
B_m=\C\Sym_m\ltimes \C[X_1,\ldots,X_m,Y_1,\ldots,Y_m].
\]
We naturally have $A_m\subset B_m$, with the additional relations given by
\[
Y_iX_j=X_jY_i,\qquad Y_iY_j=Y_jY_i,\qquad wY_i=Y_{w(i)}w
\quad (1\le i,j\le m,\; w\in \Sym_m).
\]

The algebra $A$ is graded by
$$\deg w = 0 \qquad w \in \Sym_m, \quad \text{and} \quad \deg X_i = 1 \qquad (1 \le i \le m).$$

Let $a\mapsto a^*$ be the anti-involution of $A$ given by
$X_i^*=X_i$ and $w^*=w^{-1}$. For a graded left $A$-module $M$,
write $M^\op$ for the right module with action $v\cdot a=a^*v$.
The same anti-involution makes $M^\vee$ a graded left $A$-module
via $(af)(v)=f(a^*v)$. For $M\in A\gmod$, the restricted dual
$M^\vee$ belongs to $A\gmod$ if and only if $\dim M<\infty$.

For each $\la =\{\la_i\}_i \in \Par_m$, we set
$$\Sym_\la := \prod_{i = 1}^{\ell(\la)} \Sym_{\la_i} \subset \Sym_m.$$

For each $\la \in \Par_m$, let $L_\la$ be the corresponding irreducible
$\Sym_m$-module. With our conventions,
$$L_{(m)} = \mathsf{triv}, \quad L_{(1^m)} = \mathsf{sgn}, \quad L_\la \otimes\mathsf{sgn} \cong L_{\la'}, \quad \text{and} \quad \Hom_{\Sym_\la} ( \C, L_\la ) \neq 0.$$

We may regard $L_\la$ as a simple graded $A$-module concentrated in degree zero. We have $L_\la \cong L_\la^{\vee}$ for each $\la \in \Par_m$ since $\Sym_m$ is a real reflection group. Let $e_\la \in \C \Sym_m$ be a primitive idempotent such that $L_\la \cong \C \Sym_m e_\la$. We set
\[
P_\la := A e_\la \cong \C[X_1,\ldots,X_m] \otimes L_\la \qquad \la \in \Par_m.
\]

\begin{lem}[See, e.g.,~{\cite[Lemma~2.2]{Kat15}}]\label{lem:Asp}
Up to grading shift, the modules $\{L_\la \}_{\la \in \Par_m}$
form a complete set of representatives of the simple objects in
$A \gmod$. For each $\la \in \Par_m$, the graded $A$-module $P_\la$
is the projective cover of $L_\la$ in $A \gmod$.
\end{lem}

Note that tensoring with $\mathsf{sgn}$ over $\C$ yields an involution $M \mapsto M^{\circledast}$ on the category $A \gmod$ such that $( L_\la )^{\circledast} = L_{\la'}$ and $( P_\la )^{\circledast} = P_{\la'}$ for each $\la \in \Par_m$. We use the same notation for tensoring bigraded $B_m$-modules with $\mathsf{sgn}$ in bidegree $(0,0)$.

For $M \in A \gmod$, we set
\begin{align*}
[M:L_\la]_q & := \gdim \hom_A ( P_\la, M ) &  (\la \in \Par_m), \quad \text{and} \\
\gch M & := \sum_{\mu \in \Par_m} [M:L_\mu]_q \cdot \ws_\mu & \in \bigoplus_{\mu \in \Par_m} \Q(\!(q)\!) \ws_\mu.
\end{align*}

\begin{thm}[See~{\cite[Theorem~7.5.6(iii)]{MR01}}, cf.~{\cite[Theorem~1.7]{Kat22b}}]\label{thm:gdimA}
The global dimension of $A$ is finite. In particular, every $M \in A \gmod$ admits a finite projective resolution.
\end{thm}

\subsection{Representation theory of current algebras}

Let $\g[z]\gmod_m$ denote the category of finitely generated graded
$\g[z]$-modules $M$ with finite-dimensional graded pieces such that,
as a $\g$-module, $M$ is a direct sum of modules $V_\la^*$ with
$\la\in\Par_m(n)$. By Lemma~\ref{lem:interval} and the definition
of dominance, these labels are precisely the dominant weights
$\la\le m\epsilon_1$. We regard $V_\la^*$ as a simple graded $\g[z]$-module
in degree zero by evaluation at $z=0$.

For a graded $\g$-module $M$ with finite-dimensional graded pieces,
define the graded multiplicity
\[
 [M:V_\la^*]_q:=\sum_{i\in\Z}q^i\dim\Hom_{\g}(V_\la^*,M_i)
 \qquad(\la\in\sP^+).
\]
We interpret this sum degree by degree. For $M\in\g[z]\gmod_m$,
define the graded character by
\[
 \gch M=\sum_{\la\in\Par_m(n)}[M:V_\la^*]_q\,\ws_\la\in{\bm \La}_q.
\]

\begin{thm}[Feigin--Khoroshkin--Makedonskyi~\cite{FKM19}, Flicker~\cite{Fl21}]\label{thm:FKM}
Assume $n > m$. We set
$$\bW_{\varpi_1}:=V^*\otimes\C[z]=(\C^n)^*\otimes\C[z],$$
with current-algebra action $(az^r)(v\otimes z^s)=(av)\otimes z^{r+s}$,
where $a$ acts on $V^*$ by the dual representation. We have
\begin{equation}
A \cong A_m^{\op} \cong \cend_{U(\g[z])}(\bW_{\varpi_1}^{\otimes m}),	\label{eqn:progen}
\end{equation}
where $X_i$ corresponds to the action of $z$ on the $i$-th tensor component of $\bW_{\varpi_1}^{\otimes m}$.
This gives a right action of $A_m$ on the tensor power that commutes
with the current-algebra action. Each permutation acts on the right
by permuting the tensor factors according to its inverse.

Moreover, $\bW_{\varpi_1}^{\otimes m}$ is projective as a right
$A$-module. The functors
\begin{align*}
\WS : \, & A \gmod \ni M \mapsto ( \bW_{\varpi_1} ^{\otimes m} ) \otimes_{A} M \in \g[z] \gmod_m,\quad\text{and}\\
\SW : \, & \g[z] \gmod_m \ni M \mapsto \hom_{U(\g [z])}( \bW_{\varpi_1} ^{\otimes m}, M ) \in A \gmod
\end{align*}
are quasi-inverse equivalences. On simple modules concentrated in
degree zero, the first functor satisfies
\begin{equation}\label{eqn:SWsimple}
\WS ( L_\la ) \cong V_\la^* \qquad (\la \in \Par_m).
\end{equation}
\end{thm}

\begin{cor}\label{cor:numeq}
Keep the setting of Theorem~\ref{thm:FKM}. 
For $M \in \g[z]\gmod_m$, we have
\[
\gch \SW ( M ) = \gch M.
\]
\end{cor}
\begin{proof}
This is a direct consequence of the exactness of $\SW$, together with~\eqref{eqn:SWsimple}.
\end{proof}

\subsection{A geometric realization of Catalan functions}

We recall the following results from~\cite{Kat23a}.

\begin{defn}[Root ideal]\label{defn:ri}
A subset $\Psi \subset \Delta^+$ is called a root ideal (of $\g$) if and only if
 $$( \Psi + \Delta^+ )\cap \Delta^+ \subset \Psi.$$
Such a $\Psi$ is a root ideal of size $n$, where $n$ is the size of the ambient $\g=\g_n$.
\end{defn}

\begin{thm}[Cellini--Papi~\cite{Cel00}]
The set of $B$-submodules of $\gn$ is in bijection with the set of root ideals of $\Delta^+$.
\end{thm}

To each root ideal $\Psi$ we associate two $B$-submodules, defined by
$$\gn (\Psi):=\bigoplus_{\al_{ij}\in\Psi}\C E_{ij}\subset\gn,\qquad
\gn(\Psi)^{\perp}:=\gb\oplus\bigoplus_{\substack{1\le i<j\le n\\\al_{ij}\notin\Psi}}\C E_{ji}\subset\g.$$
The second submodule is the orthogonal complement of the first
under the trace pairing, since $\operatorname{tr}(YE_{ij})=Y_{ji}$.
We sometimes identify $\Psi$ with $\gn(\Psi)$, so that containment
of root ideals corresponds to inclusion of subspaces. We set
$$T^*_\Psi X := G \times^B \gn( \Psi) \subset G \times^B \gn = T^* X \subset T^{\perp}_\Psi X := G \times^B \gn( \Psi )^{\perp} \subset G / B \times \g.$$
We have $X = T^*_{\varnothing} X \subset T^*_\Psi X \subset T^*_{\Delta^+} X = T^* X$. For $\la \in \sP$, let $\cO_{T^*_\Psi X} ( \la )$ and $\cO_{T^{\perp}_\Psi X} ( \la )$ denote the $(\Gm \times G)$-equivariant line bundles on $T^*_\Psi X$ and $T^{\perp}_\Psi X$ pulled back from $G/B$, respectively.

\begin{thm}[{\cite[Theorems~A, 3.10 and~4.4, Corollary~4.7]{Kat23a}}]\label{thm:Cat}
Let $\Psi$ be a root ideal. There exists a smooth connected projective
variety $\sX_\Psi$ with an action of $\widehat{G}[\![z]\!]$ satisfying
the following conditions.
\begin{enumerate}
\item The variety $\sX_\Psi$ contains $T^*_\Psi X$ as a
$(\Gm \times G)$-stable dense Zariski open subset.
\item $T^*_\Psi X$ is the attracting set of $X \subset \sX_\Psi$ with respect to the $\Gm$-action.
\item For each $\la \in \sP$, there exists a $\widehat{G}[\![z]\!]$-equivariant line bundle $\cO_{\sX_\Psi} ( \la )$ such that its restriction to $T^*_\Psi X$ is $\cO_{T^*_\Psi X} ( \la )$.
\item For each $\la \in \Par(n)$, we have
\[
H^{>0} ( \sX_\Psi, \cO_{\sX_\Psi} ( \la )) = 0\quad\text{and}\quad H^{>0} ( T^*_\Psi X, \cO_{T^*_\Psi X} ( \la ))=0.
\]
Moreover, 
\begin{equation}
 [H^0 ( \sX_\Psi, \cO_{\sX_\Psi} ( \la )):V_{\mu}^*]_q = [H^0 ( T^*_\Psi X, \cO_{T^*_\Psi X} ( \la )):V_{\mu}^*]_q \qquad (\mu \in \Par(n)),\label{eqn:HPtrunc}
\end{equation}
and the left-hand side is zero for $\mu \in \sP^+ \setminus \Par(n)$.
\end{enumerate}
\end{thm}

In~\cite{Kat23a}, the vanishing in Theorem~A(3) reduces the alternating
sum in (0.1) to (0.2), which therefore equals the character in Theorem~A(2).
Comparing Schur coefficients gives~\eqref{eqn:HPtrunc}, since the
inverse rotation action used in the introduction of~\cite{Kat23a}
cancels the degree reversal under restricted duality.
Since this is the full character of the restricted dual, only partitions
occur on the left-hand side of~\eqref{eqn:HPtrunc}.

\begin{thm}[{\cite[Theorem~C]{Kat23a}}]\label{thm:Cat-sh}
Let $\Psi$ be a root ideal and $\la \in \Par(n)$. Differentiating the
action of $\widehat{G}[\![z]\!]$ makes
$H^0 ( \sX_\Psi, \cO_{\sX_\Psi} ( \la ))$ a graded $\g[z]$-module
with simple head $V_{\la}^*$.
\end{thm}

\subsection{$k$-Schur modules and Chen--Haiman modules}\label{sec:ksch}
For $\la\in\Par(n)$ and $k>0$ set
\begin{equation}
\mathsf o^k_\la(i):=\max\{i, i+k-\la_i\}\qquad(1\le i\le n).\label{eqn:okdef}
\end{equation}
Define the root ideal $\Psi[\la,k]$ by
\[
\gn(\Psi[\la,k])=\bigoplus_{1 \le i \le \mathsf o^k_\la(i) < j \le n} \C E_{ij} \subset \gn.
\]
For $\la \in \Par_m (n)$, define
\[
\sk_\la := H^0 ( \sX_{\Psi[\la,k]}, \cO_{\sX_{\Psi[\la,k]}} (\la) )\in \g[z]\gmod_m,
\]
and refer to $\sk_\la$ as the $k$-Schur module. For each $\la \in \Par_m^{(k)}$, we view $\la$ in $\Par_m^{(k)}(m+s)$ and set
\[
\ssc^{(k)}_{\la} := \SW \bigl(\sk_\la\bigr) \in A_m\gmod,
\]
where $\SW$ denotes the Schur--Weyl duality functor for $\g=\mathfrak{gl}(m+s)$ $(s > 0)$.
We call $\ssc^{(k)}_{\la}$ the Chen--Haiman module.
The graded isomorphism class of $\ssc^{(k)}_\la$ is independent
of $s$ by~\cite[Corollary~4.17]{Kat25av4}.

\begin{thm}[See, e.g.,~{\cite[Theorem~4.4]{Kat25av4}}]\label{thm:ksch}
For every $\la \in \Par_m^{(k)} (n)$,
\[
\ws_\la^{(k)} = \sum_{\mu\in\Par_m(n)} [\sk_\la : V_{\mu}^*]_q \,\ws_{\mu},
\]
where $\ws_\la^{(k)}$ denotes the $k$-Schur function
of~\cite[(2.4)]{BMPS}, with $q$ in place of $t$.
\end{thm}

\begin{cor}[{\cite[Corollary~4.15]{Kat25av4}}]\label{cor:kdual}
For $k\in\Z_{>0}$ and $\la\in\Par_m^{(k)}$, we have
\[
(\ssc^{(k)}_\la)^{\circledast} \cong \mathsf q^{d_k(\la)}\, (\ssc^{(k)}_{\la^{\omega_k}})^{\vee}.
\]
\end{cor}

\begin{lem}[{\cite[Lemma~9.1]{Kat25av4}}]\label{lem:fres}
Let $M$ be a finite-dimensional graded $A_m$-module such that
\[
  \ext^{\bullet}_{A_m}\bigl(M,L_{\mu}\bigr)=0 \qquad\text{for every }\mu \in \Par_m \setminus \Par^{(k)}_m.
\]
Then $M$ admits a finite resolution
\[
0 \to Q_r \to Q_{r-1} \to \cdots \to Q_1 \to Q_0 \to M \to 0
\]
whose terms $Q_0,\ldots,Q_r$ are finite-dimensional $\ssc^{(k)}$-filtered modules.
\end{lem}

\section{Extension of the current-algebra action}\label{sec:ce}

We use polynomial vector fields to define a graded current-algebra
action on sections of line bundles pulled back from $G/B$ to the
associated bundles $G\times^B\gq$.
On the cotangent subbundles used to realize Catalan functions, we
identify this action with the differentiated loop-group action using
affine root-subgroup coordinates. We then describe the polynomial part
of global sections in terms of tensor-valued polynomial functions.

For arbitrary $n>0$, we use the group, flag variety, and loop
rotation of Subsection~\ref{subsec:roots}. A subscript $n$ indicates
the size when needed.

\subsection{Polynomial vector fields}

Let $\gq \subset\g$ be a $(B\times\Gm)$-stable closed subscheme,
where $B$ acts by conjugation and $\Gm$ by $\xi\mapsto t^{-1}\xi$.
Set $Z_\gq=G\times^B \gq$ and let $\pi_\gq:Z_\gq \to X$ be the
projection. For $\la\in\sP$, set
$\cO_{Z_\gq}(\la)=\pi_\gq^*\cO_X(\la)$, with $\Gm$ acting trivially
on $\cO_X(\la)$. Examples of $Z_\gq$ include $T^*_\Psi X$ and
$T^{\perp}_\Psi X$ for any root ideal $\Psi$.
Write $I=\C[\g]^G$ and let $I_+$ be its positive-degree ideal.

\begin{prop}\label{prop:acl}
For each such $\gq$ and $\la\in\sP$, the sheaf $\cO_{Z_\gq}(\la)$
admits a graded $\g[z]$-action by polynomial vector fields.
It lifts an infinitesimal action on $Z_\gq$, is compatible with
restriction along inclusions of such closed subschemes and with
tensor products of line bundles, and commutes with multiplication
by $I$.
\end{prop}

\begin{proof}
On $Y_{-\la} := G\times\gq\times\C_{-\la}$, consider the global polynomial vector field
\begin{equation}\label{eqn:cel}
\mathsf v_{a,r}(g,\xi,c)=(ag\xi^r,0,0) \in \g \times \gq \times \C, \qquad \xi^0=\Id,
\end{equation}
where $r\ge0$ and $\xi^r$ is the $r$-th matrix power of $\xi \in \gq \subset \g$.
We take $a\in\g$ for $r=0$ and $a\in\g_\circ$ for $r>0$.
The first component is tangent to the open subscheme $G$ of $\End(V)$.
The right $B$-action is given by $(g,\xi,c)b=(gb,b^{-1}\xi b,b^{-1}c)$,
with the last coordinate in $\C_{-\la}$. The equality
$a(gb)(b^{-1}\xi b)^r=ag\xi^rb$ shows that the field descends to $Y_{-\la} / B$, which is the total space of $\cO_{Z_\gq}(\la)$.
On sections, written as functions with
$f(gb,b^{-1}\xi b)=\la(b)f(g,\xi)$, its action is
\begin{equation}\label{eqn:ces}
az^r\cdot f(g,\xi)
=-\left.\frac{d}{dt}\right|_{t=0}f(g+tag\xi^r,\xi).
\end{equation}

On matrix coordinates the commutator of the two vector-field
derivations has first component $(ba-ab)g\xi^{r+s}$, so
\[
[\mathsf v_{a,r},\mathsf v_{b,s}]=-\mathsf v_{[a,b],r+s}.
\]

With the minus sign in~\eqref{eqn:ces}, the commutator of the
operators on sections is therefore the action of $[a,b]z^{r+s}$.
This gives the required Lie algebra action.

Since $\xi^r$ is homogeneous of degree $r$ in the fiber coordinates,
the operator raises the degree of a section by $r$. Compatibility
with restriction follows because the field leaves $\xi$ fixed.
Compatibility with tensor products follows from the product rule.
For $p\in I$, the pullback of $p$ along $[g,\xi]\mapsto g\xi g^{-1}$
is $p(\xi)$, so the operators commute with multiplication by $p(\xi)$.
\end{proof}

\subsection{Affine roots, weights and highest-weight modules}\label{subsec:affine}

Assume $n>1$. We use the type $\mathsf A_{n-1}^{(1)}$ conventions of
\cite[Sections~1.1, 1.2, and~1.4]{Kat23a}. For the general loop-group
realization, see \cite[Section~2.5]{Zhu17}.

Put $\mathcal O=\C[\![z]\!]$ and
$G(\!(z)\!)=(\C^\times\Id)\cdot\SL(n,\C(\!(z)\!))$.
Let $G^{\det}(\!(z)\!)$ be its determinant central extension by
$\Gm^{\mathrm{ce}}$, and put
$\widetilde G(\!(z)\!)=\Gm\ltimes G^{\det}(\!(z)\!)$, with the first
factor acting by loop rotation. Over $h\in G[\![z]\!]$ the lattices
$h\mathcal O^n$ and $\mathcal O^n$ coincide, so the unit in their
relative determinant line gives the canonical splitting.
The splitting is preserved by rotation. We use it to restrict the
action to $\widehat G[\![z]\!]$ and then differentiate on the polynomial
subalgebra $\g[z]$.

Write $\wp$ and $\delta$ for the standard characters of the determinant
center and the rotation torus, respectively, extended trivially to the
other factors of $T\times\Gm\times\Gm^{\mathrm{ce}}$.
For $1\le i\le n$, let $L(\La_i)$ be the irreducible integrable
representation of $\widetilde G(\!(z)\!)$ with highest weight
$\La_i=\varpi_i+\wp$, where we pull back $\varpi_i$ from $T$.
Choose a nonzero highest-weight vector $\bv_{\La_i}\in L(\La_i)$.
The line $\C\bv_{\La_i}$ has level one, finite weight $\varpi_i$, and
rotation degree zero. Here $\varpi_n$ extends to Laurent loops by their
constant determinant.

For $a<b$, the root subgroup used below has weight
$\al_{ab}-\delta$ and is the unipotent lift of
$\{\Id+t z^{-1}E_{ab}\mid t\in\C\}$. Its parameter $t$ acts on
$L(\La_i)$ by $\exp(t z^{-1}E_{ab})$.

\subsection{Root-subgroup coordinates and comparison of the actions}\label{subsec:root-chart}

Let $n>1$ and let $\Psi$ be a root ideal. In the level-one modules
of Subsection~\ref{subsec:affine}, the fundamental projective coordinates
give the $\widehat G[\![z]\!]$-equivariant closed immersion~\cite[(3.9)]{Kat23a}
\[
\sX_\Psi\hookrightarrow\prod_{i=1}^n\P(L(\La_i)).
\]
The tautological line on the $i$-th factor pulls back to
$\cO_{\sX_\Psi}(-\varpi_i)$ with the $\widehat G[\![z]\!]$-linearization
of Theorem~\ref{thm:Cat}\textup{(3)}.

The standard big cells in the successive projective-space bundles
of~\cite[Proposition~3.7]{Kat23a} give the ordered root-subgroup
chart~\cite[(4.11)]{Kat23a}, centered at the tuple of highest lines
$([\bv_{\La_i}])_{i=1}^n$. By~\cite[proof of Theorem~4.4 and~(4.12)]{Kat23a},
this chart contains the attracting fiber over $B/B\in X$ for
$\Psi\ne\emptyset$ in Theorem~\ref{thm:Cat}\textup{(1)(2)}. The rotation-degree-zero
parameters vanish on this fiber. The remaining parameters are those
of the root subgroups $\Id+\C z^{-1}E_{ij}$ for $\al_{ij}\in\Psi$.
Their affine roots are $\al_{ij}-\delta$, of rotation degree $-1$.
For $\xi\in\gn(\Psi)$, let $\xi_j$ be the matrix obtained by retaining
only the $j$-th column of $\xi$ and put $S_i=\sum_{j\le i}\xi_j$.
The root subgroups within column $j$ commute and their product is
$\Id+z^{-1}\xi_j$. The $i$-th projection uses the factors through
column $i$. Thus the $i$-th projective coordinate at $[g,\xi]$ ($g \in G$) is
\begin{equation}\label{eqn:cec}
[gQ_i(\xi)\bv_{\La_i}],\qquad
Q_i(\xi)=\prod_{j=1}^i(\Id+z^{-1}\xi_j)
        =(\Id-z^{-1}S_i)^{-1}.
\end{equation}
Here $g$ acts by its constant-loop lift, and each column factor acts
on $\bv_{\La_i}$ through the lifted real root subgroups of
Subsection~\ref{subsec:affine}. The product is in increasing
column order. Since $\xi_j\xi_\ell=0$ for $j\ge\ell$, the inverse
product reduces to $\Id-z^{-1}S_i$. For $\Psi=\emptyset$ the formula
is the usual projective embedding of $X$, with $Q_i(0)=\Id$.

Put $U_i=\langle e_1,\ldots,e_i\rangle\subset V$.
Consider the standard lattice $M_i=z\mathcal O^n+\mathcal O U_i$
(see~\cite[proof of Lemma~3.5]{Kat23a} and~\cite[Proposition~6.1]{Kod26}).
Applying the same loop $gQ_i(\xi)$ as in~\eqref{eqn:cec} to $M_i$
gives $gL_i$, where $L_i=Q_i(\xi)M_i$.

\begin{lem}\label{lem:chart-lattice}
For $\xi\in\gn(\Psi)$ and $1\le i\le n$, we have
\[
 Q_i(\xi)u=z(z-\xi)^{-1}u\quad(u\in U_i),\qquad
 L_i=z\mathcal O^n+z(z-\xi)^{-1}U_i .
\]
\end{lem}

\begin{proof}
Since $S_i$ and $\xi$ agree on $U_i$ and preserve it, the first
identity follows from~\eqref{eqn:cec}. For the second, observe that
\[
 Q_i(\xi)^{-1}z\mathcal O^n=(z-S_i)\mathcal O^n
 \subset z\mathcal O^n+\mathcal O U_i,
\]
so $z\mathcal O^n\subset L_i$. The standard lattice is generated over
$\mathcal O$ by $e_1,\ldots,e_i,ze_{i+1},\ldots,ze_n$.
For $j>i$ we have $S_i e_j=0$ and hence $Q_i(\xi)ze_j=ze_j$.
Thus the classes of $Q_i(\xi)e_1,\ldots,Q_i(\xi)e_i$ generate
$L_i/z\mathcal O^n$ over $\mathcal O$.

They already span this quotient over $\C$. Indeed, for $u\in U_i$,
\[
 zQ_i(\xi)u=zu+Q_i(\xi)\xi u
 \equiv Q_i(\xi)\xi u\pmod{z\mathcal O^n}.
\]
Since $\xi$ is nilpotent, this gives
$f(z)Q_i(\xi)u\equiv Q_i(\xi)f(\xi)u\pmod{z\mathcal O^n}$
for every $f\in\mathcal O$, with $f(\xi)u\in U_i$.
Thus $L_i=z\mathcal O^n+Q_i(\xi)U_i$, as asserted.
\end{proof}

To compare the two lifts of the current-algebra action, we compute
how the infinitesimal stabilizer acts on the corresponding lines.
We use the lattice model of the affine Grassmannian
\cite[Sections~3.1.3--3.1.4]{MWY22}. In this model the Pl\"ucker line
at $L$, normalized relative to $L_0=\mathcal O^n$, is
$D(L,L_0)=\det(L/M)\otimes\det(L_0/M)^{-1}$ for a common sublattice
$M$ of finite codimension in both lattices. This is independent of $M$
by multiplicativity of determinants \cite[Lemma~1.5.6]{Zhu17}.
A lift of a loop $h$ in the determinant extension is given by
$v\in D(hL_0,L_0)^\times$. It carries a vector $\ell$ in the line at
$L$ to $h(\ell)\otimes v$ in the line at $hL$, by transitivity of
relative determinants. For positive loops the splitting of
Subsection~\ref{subsec:affine} takes $v=1$. Loop rotation also preserves
$L_0$ and acts by natural transport on the quotient determinants.

At $M_i$, taking $M=z\mathcal O^n$ gives the quotients $U_i$ and $V$.
Thus $D(M_i,L_0)$ has finite weight $\varpi_i-\varpi_n$, level one,
and rotation degree zero. Hence $D(M_i,L_0)\otimes\C_{\varpi_n}$ and
$\C\bv_{\La_i}$ have the same extended torus character $\La_i$,
including when $i=n$.

We compare the two lines on the infinitesimal stabilizer of $M_i$.
Laurent polynomial loops suffice since $Q_i(\xi)^{\pm1}$ are Laurent
polynomials. In view of the basis $e_1,\ldots,e_i,ze_{i+1},\ldots,ze_n$
of $M_i$ and the constant trace condition, the matrix part of this
stabilizer is
\[
 \{x\in\g\mid xU_i\subseteq U_i\}
 \oplus (\g_\circ\otimes z\C[z])
 \oplus\bigoplus_{a\le i<b}\C z^{-1}E_{ab}.
\]
The constant part preserves the highest line $\bigwedge^i U_i$ in the
$G$-module $\bigwedge^i V$ generated by $\bv_{\La_i}$, and the positive
modes kill $\bv_{\La_i}$. For $a\le i<b$, the coroot $K-(E_{aa}-E_{bb})$ of
$\delta-\al_{ab}$ acts on $\bv_{\La_i}$ by
$1-\langle\varpi_i,\al_{ab}\rangle=0$,
where $K$ is the central element with $d\wp(K)=1$.
Hence $z^{-1}E_{ab}$ kills $\bv_{\La_i}$ by integrability.
Thus both lines are stable. All nonzero weight spaces of the stabilizer
for $T$ and loop rotation act by zero on both lines, so the two
infinitesimal characters agree.

Transporting this equality by the lift of $gQ_i(\xi)$
in~\eqref{eqn:cec}, we see that the stabilizer of $gL_i$
in $\g[z]$ acts by the same character on
$\C gQ_i(\xi)\bv_{\La_i}$ and on
\[
 D(gL_i,L_0)\otimes\C_{\varpi_n}
 \cong\det(gL_i/z\mathcal O^n).
\]
Here we use Lemma~\ref{lem:chart-lattice}, the positive-loop
splitting, and $\det(\mathcal O^n/z\mathcal O^n)\cong\C_{\varpi_n}$.

\begin{thm}\label{thm:ce}
For each root ideal $\Psi$ and $\la\in\sP$, the action
on $\cO_{T^\perp_\Psi X}(\la)$ of
Proposition~\ref{prop:acl} has the following
properties:
\begin{enumerate}
\item Its restriction
to $\cO_{T^*_\Phi X}(\la)$, for any root ideal $\Phi$, is the differentiation of the
$\widehat G[\![z]\!]$-equivariant structure in
Theorem~\ref{thm:Cat}\textup{(3)}.
\item If $\Phi\subset\Psi$, the restriction from
$T^\perp_\Phi X$ to $T^\perp_\Psi X$ is compatible with
the graded $\g[z]$-actions on the indicated sheaves.
\end{enumerate}
\end{thm}

\begin{proof}
For all $\Phi,\Psi$ we have $\gn(\Phi)\subset\gb\subset\gn(\Psi)^\perp$,
so the restriction in (1) is defined. If $\Phi\subset\Psi$, then
$\gn(\Psi)^\perp\subset\gn(\Phi)^\perp$. The field in~\eqref{eqn:cel}
leaves $\xi$ fixed, so its restriction to the smaller space is given
by the same formula. This proves (2).

For (1), the degree-zero actions both come from the constant $G$-action.
This proves the assertion for $n=1$. Assume $n>1$.

Write $\la=\sum_i a_i\varpi_i$ in the basis of $\sP$.
On the loop-group side we take
$\cO_{\sX_\Phi}(\la)=\bigotimes_i
\cO_{\sX_\Phi}(-\varpi_i)^{\otimes(-a_i)}$, with negative tensor
powers defined by duals and with the induced
$\widehat G[\![z]\!]$-linearization from the tautological lines.
The polynomial vector-field action respects these operations as well.
Thus it suffices to compare the lifts to
$\cO_{\sX_\Phi}(-\varpi_i)$ over $T^*_\Phi X$.

Fix $[g,\xi]\in T^*_\Phi X$, $a\in\g_\circ$ and $r>0$.
Put $\eta=g\xi g^{-1}$. At this point the lift of $az^r$
in~\eqref{eqn:cel} agrees with the infinitesimal action of the
constant matrix $a\eta^r$. In particular, we have
\[
 (g+t ag\xi^r,\xi,c)=\bigl((\Id+t a\eta^r)g,\xi,c\bigr).
\]

It remains to compare $az^r$ and $a\eta^r$ in the loop-group action.
\begin{claim}\label{clm:vanish}
For every $1\le i\le n$, the operator $az^r-a\eta^r$ sends $gL_i$ into $z\mathcal O^n$.
\end{claim}

\begin{proof}[Proof of Claim~\ref{clm:vanish}]
Transporting the assertion by $g^{-1}$ reduces it to $C(z^r-\xi^r)L_i\subset z\mathcal O^n$, since
\[
 g^{-1}(az^r-a\eta^r)g=C(z^r-\xi^r),\qquad C=g^{-1}ag \in \g.
\]
By Lemma~\ref{lem:chart-lattice}, $L_i=z\mathcal O^n+Q_i(\xi)U_i$.
The operator $C(z^r-\xi^r)$ preserves $z\mathcal O^n$. For the remaining
generators, use $Q_i(\xi)u=z(z-\xi)^{-1}u$ for $u\in U_i$ to obtain
\[
 C(z^r-\xi^r)Q_i(\xi)u =zC(z^r-\xi^r)(z-\xi)^{-1}u =zC\sum_{j=0}^{r-1}z^{r-1-j}\xi^j u
 \ \in z\mathcal O^n.\qedhere
\]
\end{proof}

We return to the proof of Theorem~\ref{thm:ce}.
By Claim~\ref{clm:vanish}, $az^r-a\eta^r\in\g[z]$
annihilates $gL_i/z\mathcal O^n$ and hence its determinant.
The stabilizer calculation above therefore shows that
it annihilates $\C gQ_i(\xi)\bv_{\La_i}$ for every $i$.
Since these lines give the projective coordinates of the closed immersion,
$az^r$ and $a\eta^r$ induce the same tangent vector at $[g,\xi]$,
and their lifts agree on each tautological line.
Comparing with~\eqref{eqn:cel} gives~\textup{(1)} for $-\varpi_i$,
and taking duals and tensor products gives it for every $\la\in\sP$.
\end{proof}

\begin{rem}\label{rem:ce-fib}
The action preserves $G\times^B\gb\to\gb/\gn\cong\mathfrak t$,
$[g,\xi]\mapsto\xi+\gn$, by
\eqref{eqn:cel}. It thus restricts to
each fiber, recovering the original action on $T^*X$
at the zero fiber.
\end{rem}

\subsection{Polynomial sections and Schur--Weyl duality}

\begin{lem}\label{lem:apm}
Let $m>0$ and $\la\in\Par_m(n)$, and let $\gq$ be as in
Proposition~\ref{prop:acl}. The polynomial part
$H^0(Z_\gq,\cO_{Z_\gq}(\la))^{\mathtt{pol}}$ is a graded
$\g[z]$-submodule of $H^0(Z_\gq,\cO_{Z_\gq}(\la))$.
Put
\begin{equation}\label{eqn:Qspace}
Q_{\gq,\la}= \Hom_B ( \C_\la, (V^{\otimes m} \otimes\C[\gq]) ).
\end{equation}
By evaluation at $1\in\C_\la$, we regard elements of $Q_{\gq,\la}$
as polynomial maps from $\gq$ to $V^{\otimes m}$.
We make $Q_{\gq,\la}$ a graded $A_m$-module as follows.
The group $\Sym_m$ permutes the tensor factors of $V^{\otimes m}$.
For a polynomial map $f\in Q_{\gq,\la}$, set
$(X_j f)(\xi)=\xi^{(j)}f(\xi)$, where $\xi^{(j)}$ acts by $\xi$
on the $j$-th tensor component.

We have an isomorphism
\begin{equation}\label{eqn:Hzero}
H^0(Z_\gq,\cO_{Z_\gq}(\la))^{\mathtt{pol}} \cong
(( V ^* )^{\otimes m} \otimes Q_{\gq,\la})^{\Sym_m}
\end{equation}
under which $az^r$ acts by $\sum_{j=1}^m a^{(j)}\otimes X_j^r$,
where $a^{(j)}$ acts by $a$ on the $j$-th tensor component of $(V^*)^{\otimes m}$.

The following properties hold.
\begin{enumerate}
\item The isomorphism~\eqref{eqn:Hzero} commutes with
restriction to closed $(B\times\Gm)$-stable subschemes of $\gq$
and with multiplication by elements of $I$.
\item 
If $\gq$ is $G$-stable, then
$Q_{\gq,\la}\cong\Hom_G(V_\la,V^{\otimes m}\otimes\C[\gq])$.
\item
If $n>m$ and $Q_{\gq,\la}$ is finitely generated over
$A_m$,~\eqref{eqn:Hzero} identifies
$H^0(Z_\gq,\cO_{Z_\gq}(\la))^{\mathtt{pol}}$ with $\WS(Q_{\gq,\la})$.
\end{enumerate}
\end{lem}

\begin{proof}
The operators $X_j$ commute and satisfy $wX_jw^{-1}=X_{w(j)}$,
so they define the stated $A_m$-action together with the permutations.

Using~\eqref{eqn:ces}, write sections
as functions $f(g,\xi)$ on $G \times \gq$ with the indicated $B$-equivariance.
The polynomial $G$-part consists precisely of the functions
polynomial in the entries of $g$. Indeed, if $f$ belongs to a copy
of $V_\mu^*$ with $\mu\in\Par(n)$, then
$f(g,\xi)=(g^{-1}\cdot f)(1,\xi)$ is polynomial in $g$ by the
polynomiality of the matrix coefficients of $V_\mu$.
Conversely, only such constituents occur in $\C[\End(V)]$ under left
translation. Equivariance under $t\Id\in B$ forces the degree in $g$
to be $m$. The action in~\eqref{eqn:ces} preserves this degree.

Using the trace pairing to identify $\End(V)^*$ with $\End(V)$, we obtain
\begin{equation}\label{eqn:std-split}
\C[\End(V)]_m\cong (\End(V)^{\otimes m})^{\Sym_m}
\cong ((V^*)^{\otimes m}\otimes V^{\otimes m})^{\Sym_m}.
\end{equation}
Let $\ell\in(V^*)^{\otimes m}=(V^{\otimes m})^*$.
Under the identification by evaluation at $1\in\C_\la$,
the $B$-equivariance in~\eqref{eqn:Qspace} means that
a polynomial map $u:\gq\to V^{\otimes m}$ satisfies
\[
 b^{\otimes m}u(b^{-1}\xi b)=\la(b)u(\xi)\qquad(b\in B).
\]
The tensor $\ell\otimes u$ gives the matrix coefficient
\[
 f_{\ell,u}(g,\xi)=\ell\bigl(g^{\otimes m}u(\xi)\bigr).
\]
The displayed condition on $u$ gives
$f_{\ell,u}(gb,b^{-1}\xi b)=\la(b)f_{\ell,u}(g,\xi)$.
Simultaneously permuting the tensor factors of $\ell$ and $u$ leaves
this coefficient unchanged. Since these permutations commute with $B$,
taking the $\la$-eigenspace in~\eqref{eqn:std-split} after tensoring
with $\C[\gq]$ gives~\eqref{eqn:Hzero}.

In~\eqref{eqn:ces}, differentiating the $j$-th copy of $g$ replaces
it by $ag\xi^r$. Thus
\[
 (az^r\cdot f_{\ell,u})(g,\xi)
=-\sum_{j=1}^m\ell\!\left(
   (g^{\otimes(j-1)}\otimes ag\xi^r\otimes g^{\otimes(m-j)})u(\xi)
   \right)
=\sum_{j=1}^m f_{a^{(j)}\ell,\,X_j^r u}(g,\xi).
\]
Indeed, $X_j^r$ applies $\xi^r$ to the $j$-th tensor component
of $u(\xi)$, and the dual action on the same component of $\ell$
is given by
$(a\ell_j)(v)=-\ell_j(av)$ for $\ell_j\in V^*$.

The assignment $\ell\otimes u\mapsto f_{\ell,u}$ commutes with
restriction to closed subschemes of $\gq$ and with multiplication
by elements of $I$. This proves~\textup{(1)}.
If $\gq$ is $G$-stable, complete reducibility shows that evaluation
at a fixed nonzero highest-weight vector of $V_\la$ identifies
$\Hom_G(V_\la,V^{\otimes m}\otimes\C[\gq])$ with the $B$-eigenspace
of weight $\la$ in $V^{\otimes m}\otimes\C[\gq]$. This proves~\textup{(2)}.

For~\textup{(3)}, Theorem~\ref{thm:FKM} gives
\begin{align*}
\WS(Q_{\gq,\la})=& \bW_{\varpi_1}^{\otimes m}\otimes_{A_m}Q_{\gq,\la}\cong
\bigl((V^*)^{\otimes m}\otimes\C[X_1,\ldots,X_m]\bigr)\otimes_{A_m}Q_{\gq,\la}\\
& \cong (V^*)^{\otimes m}\otimes_{\C\Sym_m}Q_{\gq,\la} \cong
((V^*)^{\otimes m}\otimes Q_{\gq,\la})^{\Sym_m}.
\end{align*}
By semisimplicity of $\mathbb C\mathfrak S_m$, the balanced tensor
product pairs matching simple blocks by evaluation. On the $L_\nu$-block,
the identification $L_\nu^*\otimes L_\nu\cong\operatorname{End}(L_\nu)$
takes averaging to the map
$A\mapsto \operatorname{tr}(A)\operatorname{id}_{L_\nu}/\dim L_\nu$.
Taking the trace recovers the evaluation pairing. Since the current
operators commute with the diagonal action, the resulting isomorphism
respects the current-algebra action.
\end{proof}

\begin{cor}\label{cor:air}
Keep the setting of Lemma~\ref{lem:apm}.
The span of the polynomial $G$-submodules of
$H^0(Z_\gq,\cO_{Z_\gq}(\la))/I_{+}H^0(Z_\gq,\cO_{Z_\gq}(\la))$ is
\begin{equation}\label{eqn:cquot}
H^0(Z_\gq,\cO_{Z_\gq}(\la))^{\mathtt{pol}}/
I_{+}H^0(Z_\gq,\cO_{Z_\gq}(\la))^{\mathtt{pol}},
\end{equation}
a graded $\g[z]$-submodule. An inclusion $\gq'\subseteq\gq$
of closed $(B\times\Gm)$-stable subschemes induces a restriction map
from the quotient in~\eqref{eqn:cquot} to the corresponding quotient for $\gq'$.
\end{cor}

\begin{proof}
Taking the polynomial $G$-part is exact, and the generators of $I_{+}$
are $G$-invariant. Thus taking $\mathtt{pol}$ commutes with
the quotient. The multiplication and restriction maps commute with
the current action by
Proposition~\ref{prop:acl}.
\end{proof}

\section{The algebra $E_{m,n}$}\label{sec:Em}

Fix $m>0$ and let the size $n>0$ vary. In the notation of
Section~\ref{sec:ce}, write $I_n$ and $I_{n,+}$ for $I$ and $I_+$
at size $n$, respectively. Put $J=\C[u_1,u_2,\ldots]$ with
$\deg u_r=r$ and set $R_n=\C[\g_n]/I_{n,+}\C[\g_n]$.

We describe $E_{m,n}$ and its degreewise limit using permutations
of the tensor factors, the matrix action on each tensor component
from Section~\ref{sec:ce}, and trace functions. We introduce the exact functors $F^-$ and $F^+$
from equivariant $\C[\g]$-modules to left and right $E_{m,n}$-modules,
respectively. Using Schur--Weyl duality on polynomial sections modulo
the positive-degree invariants, we recover the projective $A_m$-modules
as degreewise limits.

Let
\[
E_{m,n}=(\End(V^{\otimes m})\otimes\C[\g])^G,
\qquad
\overline{E}_{m,n}=E_{m,n}/I_{n,+}E_{m,n}.
\]
Multiplication in $E_{m,n}$ is pointwise composition of
$\End(V^{\otimes m})$-valued polynomial functions on $\g$.
The quotient $\overline E_{m,n}$ inherits this multiplication.

Let $\zeta\in\g_n\otimes\C[\g]$ be the universal matrix, so that
$\zeta(\xi)=\xi$ for $\xi\in\g_n$. Define the graded algebra map
$\Xi_n:A_m\otimes J\to E_{m,n}$ by
\[
 \Xi_n(w)=w,\qquad \Xi_n(X_i)=\zeta^{(i)},\qquad
 \Xi_n(u_r)=\Tr(\zeta^r)\Id .
\]
Here $w$ permutes the tensor factors, and $\zeta^{(i)}$ evaluates
at $\xi$ to the operator $\xi^{(i)}$ of Lemma~\ref{lem:apm}.

\begin{lem}\label{lem:asa}
There are graded two-sided ideals $J_{m,n}\subset A_m$
such that
\[
\overline{E}_{m,n}\cong A_m/J_{m,n},\qquad
(J_{m,n})_s=0\quad(s\le n-m),\qquad
J_{m,n+1}\subset J_{m,n}.
\]
The isomorphism from $A_m/J_{m,n}$ to $\overline E_{m,n}$ is
induced by restricting $\Xi_n$ to $A_m\otimes 1$
and composing with the quotient map
$E_{m,n}\twoheadrightarrow\overline E_{m,n}$.
\end{lem}

\begin{proof}
We first establish the following degreewise statement about $\Xi_n$.

\begin{claim}\label{clm:dPhi}
For every $s\ge0$, the map $(\Xi_n)_s:(A_m\otimes J)_s\to(E_{m,n})_s$
is surjective, and it is an isomorphism if $n\ge m+s$.
\end{claim}

\begin{proof}[Proof of Claim~\ref{clm:dPhi}]
By the definition of $E_{m,n}$ and~\eqref{eqn:std-split} in degree $s$,
\begin{equation}\label{eqn:ESW}
(E_{m,n})_s\cong\End_G(V^{\otimes(m+s)})^{\Sym_s},
\end{equation}
where $\Sym_s$ acts by conjugation through permutation of the last $s$
tensor factors. To identify the degree-$s$ component of $\Xi_n$, we
compute the images of orbit averages under the Schur--Weyl map
$\C\Sym_{m+s}\to\End_G(V^{\otimes(m+s)})$.
The space $(\C\Sym_{m+s})^{\Sym_s}$ has a basis of orbit averages
\begin{equation}\label{eqn:perm}
 \theta(w)=\frac1{s!}\sum_{\sigma\in\Sym_s}
    \sigma w\sigma^{-1},
\end{equation}
one for each $\Sym_s$-orbit of $\Sym_{m+s}$.
Write $w\in\Sym_{m+s}$ as a product of disjoint cycles. Erasing the last $s$ letters
gives the cycles of $\overline w\in\Sym_m$. For each surviving letter $j$,
record the number $a_j$ of consecutive erased letters immediately preceding $j$ in its cycle.
Let $\nu$ be the partition formed by the lengths of the cycles consisting entirely of erased letters.

Conversely, insert a run of $a_j$ erased letters immediately before $j$ in its cycle
of $\overline w$ and add cycles of lengths $\nu_i$. Any two choices of labels
for these runs and cycles are conjugate under $\Sym_s$.
Thus the orbit averages~\eqref{eqn:perm} are indexed by the triples
\[
 (\overline w,(a_1,\ldots,a_m),\nu)\in\Sym_m\times\Z_{\ge0}^m\times\Par,
 \qquad \sum_{j=1}^m a_j+|\nu|=s.
\]

We let $w$ act on the left by moving the $j$-th tensor component
to position $w(j)$. Under~\eqref{eqn:ESW}, evaluation at $\xi$ is
given by the partial trace
\[
\operatorname{Tr}_{m+1,\ldots,m+s}
  ((1\otimes\xi^{\otimes s}) w)
=\left(\prod_{j=1}^m(\xi^{(j)})^{a_j}\right)\overline w
  \prod_i\Tr(\xi^{\nu_i}).
\]
At each erased position the partial trace sets the output
index equal to the input index and sums over their common value. A run of $a_j$ erased letters immediately
preceding $j$ thus applies $\xi^{a_j}$ to the component sent to
position $j$ by $\overline w$. A cycle of $\nu_i$ erased letters
contributes $\Tr(\xi^{\nu_i})$. Relabeling the last $s$ letters leaves
the partial trace unchanged, so averaging over $\Sym_s$ gives the
same value for $\theta(w)$. Mapping each basis monomial
$X_1^{a_1}\cdots X_m^{a_m}\overline w\otimes\prod_i u_{\nu_i}$
to the corresponding orbit average identifies $(\Xi_n)_s$ with the composite
\begin{equation}\label{eqn:ADE-surj}
 (A_m\otimes J)_s\xrightarrow{\sim}(\C\Sym_{m+s})^{\Sym_s}
 \longrightarrow\End_G(V^{\otimes(m+s)})^{\Sym_s}\cong(E_{m,n})_s.
\end{equation}
The middle arrow is obtained by taking $\Sym_s$-invariants of the
Schur--Weyl map. By classical Schur--Weyl duality and averaging over
$\Sym_s$, this arrow is surjective and is an isomorphism when
$n\ge m+s$.
\end{proof}

We return to the proof of Lemma~\ref{lem:asa}.
By the Chevalley restriction theorem and the Newton identities, $I_n$ is generated
by $\Tr(\xi^r)$ for $1\le r\le n$. Since $\Xi_n$ is surjective and
sends $u_r$ to $\Tr(\xi^r)$, we have
$\Xi_n(A_m\otimes J_{>0})=I_{n,+}E_{m,n}$. Consequently
$\overline E_{m,n}\cong A_m/J_{m,n}$, where $J_{m,n}$ is the image of
$\ker\Xi_n$ under the specialization $u_r\mapsto0$. We have
$(J_{m,n})_s=0$ for $s\le n-m$ as $\Xi_n$ is an isomorphism in this range.

To restrict from size $n+1$ to size $n$, let $\pi_n:\C^{n+1}\to\C^n$ be the
projection onto the first $n$ entries, and let
$\iota_n:\C^n\hookrightarrow\C^{n+1}$ be the standard inclusion. The map
\[
E_{m,n+1} \ni f\longmapsto\left(\xi\longmapsto
\pi_n^{\otimes m} f\!\begin{pmatrix}\xi&0\\0&0\end{pmatrix}
\iota_n^{\otimes m}\right) \in E_{m,n}
\]
intertwines $\Xi_{n+1}$ and $\Xi_n$. Indeed, at $\xi\oplus0$, the
images of $w$, $X_i$, and $u_r$ under $\Xi_{n+1}$ preserve
$(\C^n)^{\otimes m}\subset(\C^{n+1})^{\otimes m}$ and restrict to
the corresponding operators at $\xi$ under $\Xi_n$.
Thus the compatibility holds for every monomial of $A_m\otimes J$.
Since $\Xi_{n+1}$ is surjective, this intertwining identity makes the
restriction map a graded algebra homomorphism.
Thus $\ker\Xi_{n+1}\subset\ker\Xi_n$, which implies $J_{m,n+1}\subset J_{m,n}$.
\end{proof}

The restriction maps in the proof of Lemma~\ref{lem:asa} give an inverse system.
By Claim~\ref{clm:dPhi}, the compatible maps $\Xi_n$ induce the identification
\begin{equation}\label{eqn:Einf-def}
\varprojlim_n E_{m,n} = E_{m,\infty}=A_m\otimes J\qquad\text{(degreewise in graded modules)}.
\end{equation}
The next two functors relate equivariant $\C[\g]$-modules to modules over the endomorphism algebra.

Let $\C[\g]\gMod^G$ denote the category of graded $\C[\g]$-modules with a compatible rational $G$-action preserving the grading.
Write $\C[\g]\gmod^G$ for its full subcategory of modules finitely generated over $\C[\g]$.
The module $\C[\g]\otimes(V^*)^{\otimes m}$ is the $\C[\g]$-dual of $\C[\g]\otimes V^{\otimes m}$, so $\cend_{\C[\g]\gMod^G}(\C[\g]\otimes(V^*)^{\otimes m})=E_{m,n}^{\op}$.
Define two functors by
\[
\begin{aligned}
 F^-(M)&=\hom_{\C[\g]\gMod^G}(\C[\g]\otimes(V^*)^{\otimes m},M)
    &&\in E_{m,n}\gMod,\\
 F^+(M)&=\hom_{\C[\g]\gMod^G}(\C[\g]\otimes V^{\otimes m},M)
    &&\in E_{m,n}^{\op}\gMod
\end{aligned}
\]
for $M\in\C[\g]\gMod^G$. Precomposition gives the left action on
$F^-(M)$ and the right action on $F^+(M)$.

For $\nu\in\Par_m(n)$, Schur--Weyl duality gives
$e_\nu V^{\otimes m}\cong V_\nu$ for the idempotent $e_\nu$ fixed
in Subsection~\ref{subsec:Amod}. The $\C [\g]$-linear dual of
$e_\nu$ projects $\C [\g]\otimes(V^*)^{\otimes m}$ onto
$\C [\g]\otimes V_\nu^*$. Postcomposition with this dual idempotent
in $E_{m,n}^{\op}$ projects onto the space of maps into that summand.
Precomposition gives these maps a right $E_{m,n}^{\op}$-action.
Hence $F^-(\C [\g]\otimes V_\nu^*)\cong E_{m,n} e_\nu$
as graded left $E_{m,n}$-modules.

\begin{lem}\label{eqn:Fex}
The functors $F^-$ and $F^+$ are exact and send $\C[\g]\gmod^G$ into $E_{m,n}\gmod$ and $E_{m,n}^{\op}\gmod$, respectively.
\end{lem}

\begin{proof}
We prove the assertion for $F^-$. For $F^+$, replace $V$ by $V^*$.
By adjunction, $F^-(M)\cong(M\otimes_\C V^{\otimes m})^G$.
This functor is exact since $G$ is reductive.

If $M$ is finitely generated over $\C[\g]$, Hilbert's finite-generation
theorem gives finitely many generators of
$(\operatorname{Sym}_{\C[\g]}(M\otimes_\C V^{\otimes m}))^G$
homogeneous in symmetric degree. Those of degree one span $F^-(M)$
over the degree-zero part $I_n$ and hence over $E_{m,n}$.
\end{proof}

\begin{cor}\label{cor:invariant}
The map $\Xi_n:E_{m,\infty}\to E_{m,n}$ is surjective.
It is an isomorphism in degrees $\le d$ if $n\ge m+d$.
\end{cor}

\begin{proof}
Under~\eqref{eqn:Einf-def}, this is precisely the assertion of
Claim~\ref{clm:dPhi} in the proof of Lemma~\ref{lem:asa}.
\end{proof}

\begin{thm}\label{thm:apm}
Assume $n>m>0$ and let $\la\in\Par_m(n)$. We have a surjection
of graded $\g[z]$-modules
\[
\WS(P_\la)\twoheadrightarrow H_n(\la) := \frac{H^0(T^\perp_\varnothing X,
              \cO_{T^\perp_\varnothing X}(\la))^{\mathtt{pol}}}
     {I_{n,+}H^0(T^\perp_\varnothing X,
              \cO_{T^\perp_\varnothing X}(\la))^{\mathtt{pol}}}.
\]
The kernel is concentrated in degrees $\ge n-m+1$.

For fixed $\la\vdash m$, there are also surjections of graded $A_m$-modules
\[
\SW(H_{n+1}(\la))\twoheadrightarrow\SW(H_n(\la))
\qquad(n>m)
\]
compatible with the surjections from $P_\la$, and
\[
P_\la\cong\varprojlim \SW(H_n(\la))\qquad\text{(degreewise in graded modules)}.
\]
\end{thm}

\begin{proof}
Fix $n$ and the primitive idempotent $e_\la\in\C\Sym_m$ defining
$P_\la$. Classical Schur--Weyl duality identifies
$V_\la\cong e_\la V^{\otimes m}$.
For a $G$-equivariant $\C[\g]$-module $M$, taking invariants of the
surjection given by multiplication by the trace generators gives
$(I_{n,+}M)^G=I_{n,+}M^G$ by exactness, so taking $G$-invariants
commutes with the trace quotient. Thus
\begin{align*}
\overline Q:=Q_{\g,\la}/I_{n,+}Q_{\g,\la} &\cong
\Hom_G(V_\la,V^{\otimes m}\otimes R_n)
\cong \Hom_G(e_\la V^{\otimes m},V^{\otimes m}\otimes R_n)\\
&\cong \Hom_G(V^{\otimes m},V^{\otimes m}\otimes R_n)e_\la
\cong\overline E_{m,n}e_\la\cong (A_m/J_{m,n})e_\la.
\end{align*}
The first and last isomorphisms follow from
Lemma~\ref{lem:apm}\textup{(2)} and Lemma~\ref{lem:asa}, respectively.
Here right multiplication by $e_\la$ amounts to precomposition with
the projection onto $e_\la V^{\otimes m}$. In particular,
$\overline Q$ is finitely generated over $A_m$.
For $\gq=\g$, we have $Z_\gq=T^\perp_\varnothing X$. Taking the trace
quotient in~\eqref{eqn:Hzero} therefore identifies $H_n(\la)$ with
$((V^*)^{\otimes m}\otimes\overline Q)^{\Sym_m}$ by exactness of taking
$\Sym_m$-invariants. The tensor formula in the proof of
Lemma~\ref{lem:apm}\textup{(3)} gives $H_n(\la)\cong\WS(\overline Q)$.
By Theorem~\ref{thm:FKM} and the calculation of $\overline Q$ above, this yields
\[
 \SW(H_n(\la))\cong\overline Q\cong(A_m/J_{m,n})e_\la.
\]
Applying $\WS$ to $P_\la=A_me_\la\twoheadrightarrow\SW(H_n(\la))$ gives the
claimed surjection, which is an isomorphism in degrees $\le n-m$.

The inclusions $J_{m,n+1}\subset J_{m,n}$ give compatible transition
maps. For each fixed degree $s$, the degree-$s$ parts of the quotients
agree with $(P_\la)_s$ once $n\ge m+s$. This proves the remaining assertions.
\end{proof}

\section{The graded $A_m$-module $\mathsf S^{(k)}_\la$}

Fix positive integers $m,k$ and $\la\in\Par_m^{(k)}$.

We construct $\mathsf S_\la^{(k)}$ by letting the bounce operator act
on individual tensor components and placing the generating highest-weight
space in degree zero. For each $n\ge m$, we compare its relations with
those obtained from a universal Hessenberg matrix of size $n$. The two
sets of relations agree in each fixed internal degree for sufficiently
large $n$.

\subsection{A model for the graded $A_m$-module}
Pad $\la$ with infinitely many zeros and define
\[
 h(j)=j+k+1-\la_j \quad(j\ge1).
\]
Then $h(j)>j$, and $h$ is strictly increasing because $\la_j$ is nonincreasing.

On the vector space $V_\infty=\bigoplus_{j\ge1}\C e_j$, define the bounce operator by
\[
B_\la e_j=e_{h(j)}.
\]

Let $H_\la$ be the highest-weight space of weight $\la$ for $\GL(m,\C)$ in $V_m^{\otimes m}$.
By Schur--Weyl duality, $H_\la\cong L_\la$ as an $\Sym_m$-module.

For $n\ge m$, embed $V_m$ into $V_n$ as the span of the first $m$ basis vectors and pad $\la$ with zeros.
The inclusion identifies the weight-$\la$ spaces in $V_m^{\otimes m}$ and $V_n^{\otimes m}$, since a basis tensor of weight $\la$ contains no $e_b$ with $b>m$.
The additional raising operators $E_{ab}$ with $a<b$ and $b>m$ annihilate those tensors.
Thus the inclusion identifies $H_\la$ with the highest-weight space of weight $\la$ in $V_n^{\otimes m}$ for every $n\ge m$.

\begin{lem}\label{lem:bounce-chains}
Let $D=\Z_{\ge1}\setminus h(\Z_{\ge1})$. Then $|D|=k+1$, and
every $j\ge1$ can be expressed uniquely as $j=h^{r(j)}(c(j))$ $(c(j)\in D$, $r(j)\ge0)$.
\end{lem}
\begin{proof}
An index in the image has a unique preimage, and the index decreases each time a preimage is taken,
so this process reaches $D$ in finitely many steps. Take $N>\ell(\la)$. Then
$h(N)=N+k+1$, and the elements of the image at most $h(N)$ are $h(1),\ldots,h(N)$,
of which there are $N$. Every integer greater than $h(N)$ belongs to the image.
Therefore $|D|=h(N)-N=k+1$.
\end{proof}

We have an identification
\[
 V_\infty\cong\C[t]\otimes\C^{D},\qquad
 e_j\longmapsto t^{r(j)}e_{c(j)}
\]
under which $B_\la$ acts on $V_{\infty}$ by multiplication by $t$. Indeed, uniqueness in Lemma~\ref{lem:bounce-chains} gives
\[
 c(h(j))=c(j),\qquad r(h(j))=r(j)+1 .
\]
Thus the grading $\deg e_j=r(j)$ gives $B_\la$ degree one, and the tensor product grading on $V_\infty^{\otimes m}$ is nonnegative.

\begin{lem}\label{lem:highest}
Put $b_\la:=\sum_j\la_jr(j)$. Then the $\Sym_m$-subspace
$H_\la \subset V_\infty^{\otimes m}$ is concentrated in degree $b_\la$.
\end{lem}

\begin{proof}
The diagonal torus action shows that the weight-$\la$ space is spanned
by basis tensors in which $e_i$ occurs exactly $\la_i$ times for each $i$.
Each such tensor has degree $\sum_i\la_i r(i)=b_\la$, as required.
\end{proof}

\begin{lem}\label{lem:Vamb}
Let $B_\la^{(i)}$ act by $B_\la$ on the $i$-th tensor factor and by
the identity on the others. The assignment $X_i\mapsto B_\la^{(i)}$,
together with the usual permutation of tensor factors, makes
$V_\infty^{\otimes m}$ an $A_m$-module.
\end{lem}

\begin{proof}
Operators acting on distinct tensor components commute. If $w\in\Sym_m$ acts by permuting tensor factors, then $w B_\la^{(i)}w^{-1}=B_\la^{(w(i))}$. These are the defining relations of $A_m$, and each $B_\la^{(i)}$ raises the tensor product degree by one.
\end{proof}

By Lemmas~\ref{lem:highest} and~\ref{lem:Vamb}, we can define
a graded $A_m$-module for each $\la\in\Par_m^{(k)}$ by
\begin{equation}\label{eqn:dSk-def}
\mathsf S_\la^{(k)}:= \mathsf q^{-b_\la}(A_m H_\la),\qquad A_mH_\la\subset V_\infty^{\otimes m}.
\end{equation}
It is generated by its degree-$0$ part $L_\la$ and is therefore finitely generated.

\subsection{Hessenberg matrices and the bounce operator}
For each size $n\ge m$, let $\Psi_n=\Psi[\la,k+1]$ be the root ideal for $\g_n$, and write $\Psi=\Psi_n$.
Set $R_\Psi=\C[\gn(\Psi)^\perp]$. Here $h(i)=\mathsf o_\la^{k+1}(i)$ for $1\le i\le n$ by~\eqref{eqn:okdef}. Since $\Tr(\xi E_{ij})=\xi_{ji}$ $(\xi \in \g)$, the orthogonality conditions give the column bounds
\[
 F_j=\langle e_1,\ldots,e_j\rangle,\qquad
 \gn(\Psi)^\perp
 =\{\xi\in\g_n\mid \xi e_j\in F_{\min(h(j),n)}
                    \text{ for all }1\le j\le n\}.
\]
We use the same symbol $\zeta$ for the restriction of the universal
matrix to $\gn(\Psi)^\perp$, with entries in $R_\Psi$.
Fix an isomorphism $L_\la\cong H_\la$ of $\Sym_m$-modules.
It identifies $P_\la$ with $A_m\otimes_{\C\Sym_m}H_\la$,
where we place $H_\la$ in degree zero. Define
\[
 \beta_\infty :P_\la\longrightarrow\mathsf S_\la^{(k)},\qquad
 \beta_{\zeta} :P_\la\longrightarrow R_\Psi\otimes V_n^{\otimes m}
\]
by extending $1\otimes v\mapsto v$ and $1\otimes v\mapsto 1\otimes v$,
respectively, $A_m$-linearly. The actions of $X_i$ are $B_\la^{(i)}$
in the first target and $\zeta^{(i)}$ in the second.
Both maps preserve degree, using the shift in~\eqref{eqn:dSk-def} for the first
target and polynomial degree for the second. The first map is surjective by construction.
By Lemma~\ref{lem:apm}, the image of $\beta_\zeta$ is the $A_m$-submodule of
$Q_{\gn(\Psi)^\perp,\la}$ generated by the constant maps with values in $H_\la$.

\begin{lem}\label{lem:jump}
The following hold in the setting above.
\begin{enumerate}
\item For $n\ge m$, one has $\ker\beta_\infty\subseteq\ker\beta_{\zeta}$.
\item If $d\ge0$ and $n\ge m+(k+1)d$, the two kernels
agree in degrees $\le d$.
\end{enumerate}
\end{lem}

\begin{proof}
Define the $R_\Psi$-linear map $C_\zeta:R_\Psi\otimes V_\infty\to R_\Psi\otimes V_n$ by
\[
 C_\zeta e_j=
 \begin{cases}
 \zeta^{r(j)}e_{c(j)} & c(j)\le n,\\
 0 & c(j)>n.
 \end{cases}
\]

\begin{claim}\label{clm:zCB}
The map $C_\zeta$ satisfies
\begin{equation}\label{eqn:intertwine}
 \zeta C_\zeta=C_\zeta B_\la .
\end{equation}
Its restriction to $R_\Psi\otimes V_n$ is upper triangular and becomes
the identity when $\zeta$ is specialized to the truncated bounce matrix
$B_{\la,n}$, which sends $e_j$ to $e_{h(j)}$ if $h(j)\le n$ and to zero otherwise.
\end{claim}

\begin{proof}[Proof of Claim~\ref{clm:zCB}]
The identities $c(h(j))=c(j)$ and $r(h(j))=r(j)+1$ give~\eqref{eqn:intertwine}.
For $j\le n$, the column bounds give $C_\zeta e_j\in R_\Psi\otimes F_j$
by iteration along the chain from $c(j)$ to $h^{r(j)}(c(j))=j$.
The matrix $B_{\la,n}$ satisfies the same column bounds.
All indices in this chain are at most $j$, so $B_{\la,n}^{r(j)}e_{c(j)}=e_j$.
\end{proof}

We return to the proof of Lemma~\ref{lem:jump}.
Over the fraction field of $R_\Psi$, the upper triangular restriction
is invertible. Write it as the product of an upper unitriangular
matrix and a diagonal matrix. The former fixes $H_\la$ pointwise,
and the latter acts on $H_\la$ by the scalar
$a_\la(\zeta)=\prod_{j=1}^n(C_\zeta)_{jj}^{\la_j}\in R_\Psi\setminus\{0\}$.
Forgetting the grading shift and extending scalars to $R_\Psi$, we obtain
\[
 C_\zeta^{\otimes m}\beta_\infty(p)
 =a_\la(\zeta)\beta_\zeta(p)
 \qquad(p\in P_\la).
\]
Indeed, the scalar action gives this identity on $1\otimes H_\la$.
It extends to $P_\la$ by~\eqref{eqn:intertwine} and commutation with tensor permutations.
Both sides belong to the free $R_\Psi$-module $R_\Psi\otimes V_n^{\otimes m}$,
so the identity holds over $R_\Psi$ and proves~\textup{(1)}.

For~\textup{(2)}, let $p\in P_\la$ have degree at most $d$.
Each tensor index starts at some $j\le\ell(\la)$ and undergoes at most
$d$ shifts $j\mapsto h(j)\le j+k+1$. Thus $\beta_\infty(p)\in V_n^{\otimes m}$
as soon as $n\ge\max\{m,h^d(\ell(\la))\}$, in particular for $n\ge m+(k+1)d$.
Specializing the displayed identity
at $B_{\la,n}$ gives $\beta_\infty(p)=[\beta_\zeta(p)](B_{\la,n})$, since
$C_\zeta$ specializes to the identity on $V_n$ and $a_\la(B_{\la,n})=1$.
This gives the reverse kernel inclusion in degrees $\le d$. \qedhere
\end{proof}

\section{A description of projective complexes}

Keep $m,k,\la$ from the construction of $\mathsf S_\la^{(k)}$
in~\eqref{eqn:dSk-def}. Choose a size $n>m$, regard $\la$ as an element
of $\Par_m^{(k)}(n)$, and set $\Psi=\Psi[\la,k+1]$ at that size.

We compute the derived global sections of $\cO_{T^\perp_\Psi X}(\la)$
using the Koszul resolution on $X\times\g$.
For the bundles $\mathcal E_r(\la,k)$ defined below, we use
Borel--Weil--Bott to show that each irreducible constituent of
$H^j(X,\mathcal E_r(\la,k))$ has the form $V_\nu^*$ with $\nu\le\la$.
Thus the label $\nu$ is $k$-bounded. The highest weight of $V_\nu^*$
is $-w_0\nu$.
Applying $F^-$ then gives a bounded complex $P^\bullet_{\la,k}$
of projective $E_{m,n}$-modules in which the coefficients of the
differentials have positive internal degree.

Twist the Koszul resolution of the linear subbundle $T^{\perp}_\Psi X$
in $X\times\g$ by the pullback of $\cO_X(\la)$. The resulting complex
$\mathcal K^\bullet_{\la,k}$ resolves the pushforward of
$\cO_{T^{\perp}_\Psi X}(\la)$. Its term in degree $-r$ is
\begin{equation}
 \mathcal K^{-r}_{\la,k} =\mathsf q^r\mathcal E_r(\la,k)\boxtimes\cO_\g,
 \qquad \mathcal E_r(\la,k)=G\times^B\left(\C_{-\la}\otimes\bigwedge^r\gn(\Psi)\right).\label{eqn:Psi-Koszul}
\end{equation}

\begin{lem}\label{lem:bwb}
Let $r,j\ge0$. If $V_\nu^*$ occurs in $H^j(X,\mathcal E_r(\la,k))$,
then $\nu\in\Par_m^{(k)}(n)$ and $\nu\le\la$, with strict inequality
if $r>0$. Moreover, if
\begin{equation}\label{eqn:r-ineq}
r > |\Psi\cap\{\al_{ij}:j\le m\}|,
\end{equation}
then $H^j(X,\mathcal E_r(\la,k))=0$.
\end{lem}
\begin{proof}
Choose a $B$-stable filtration of
$\C_{-\la}\otimes\bigwedge^r\gn(\Psi)$ with one-dimensional
successive quotients. These are the characters $\C_{-\gamma}$
indexed by subsets $S\subseteq\Psi$ of size $r$, where
$\gamma=\la-\sum_{\al\in S}\al$.
Each component of $\kappa=\gamma+\rho\in\sP$ satisfies
$\kappa_i\ge\la_i+1>0$. If $\kappa$ is regular, we arrange its
entries in decreasing order and then subtract $\rho$ to obtain
a partition $\nu$ of $m$.

For $1\le i_1<\cdots<i_p\le n$, put $I=\{i_1,\ldots,i_p\}$.
Only roots $\al_{ab}\in S$ with $a\notin I$ and $b\in I$ contribute
positively to $\sum_{i\in I}\gamma_i$. For $b=i_t$, there are at most
$i_t-t$ such roots.
Thus, adding the contribution of $\rho$, we get
\begin{equation}\label{eqn:mu-est}
\sum_{t=1}^p \kappa_{i_t} \le \sum_{t=1}^p(\la_{i_t}+n+1-i_t)+\sum_{t=1}^p(i_t-t)
 \le \sum_{t=1}^p(\la_t+n+1-t).
\end{equation}

For regular $\kappa$, let $I_p$ be the indices of the $p$ largest components
of $\kappa$. Taking $I=I_p$ in~\eqref{eqn:mu-est} gives $\sum_{t=1}^p(\nu_t+\rho_t)$
as the left-hand side. Subtracting $\sum_{t=1}^p\rho_t$ from both sides gives, for each $p$,
\[
 \sum_{t=1}^p\nu_t\le \sum_{t=1}^p\la_t,
\]
so $\nu\le\la$.

Equality in the first inequality of~\eqref{eqn:mu-est} requires
every positive root $\al_{ab}$ with $a\notin I$ and $b\in I$ to
belong to $S$, and no root of $S$ to have $a\in I$ and $b\notin I$.
If $I\ne[1,p]$, the first condition forces $S$ to contain a simple
root, whereas $\Psi$ contains none since $\la_1\le k$. Thus equality
forces $I=[1,p]$.

Since $\la$ and $\nu$ are partitions of $m$, for every $p\ge m$ we have
\[
 \sum_{i\in I_p}\kappa_i
 =\sum_{t=1}^p(\nu_t+\rho_t)
 =m+\sum_{t=1}^p\rho_t
 =\sum_{t=1}^p(\la_t+\rho_t).
\]
Thus equality holds in~\eqref{eqn:mu-est} for $I=I_p$. The equality criterion
gives $I_p=[1,p]$ and excludes any root $\al_{ab}\in S$ with $a\le p<b$.
Taking $p=b-1$ for $b>m$ gives $S\subseteq\{\al_{ab}:b\le m\}$.
If $\nu=\la$, equality holds for every $p$, so the same argument with
$p=b-1$ excludes every root from $S$. In particular, $r>0$ forces $\nu<\la$.

By the Borel--Weil--Bott theorem, a filtration quotient contributes $V_\nu^*$ in
one degree for regular $\kappa$, with $\nu$ as above, and contributes zero
for singular $\kappa$. The long exact sequences for the filtration
therefore give the asserted restrictions on $H^j(X,\mathcal E_r(\la,k))$.

Under~\eqref{eqn:r-ineq}, every $r$-element subset of $\Psi$
contains a root $\al_{ab}$ with $b>m$. Thus every such $\kappa$
is singular, and the same long exact sequences give the vanishing.
\end{proof}

We now construct an explicit acyclic resolution of a quasi-coherent
sheaf $\mathcal F$ on the flag variety $X$. We will also use this
resolution on the first factor of the product in Section~6.

Since $T$ is reductive, $G/T$ is affine by the algebraic form of Matsushima's criterion~\cite[Theorem~3.5]{BHC62}.

Let $\theta : G/T\to X$ be the projection and $U^-$ the lower
unitriangular subgroup. The affine open charts $wU^-B/B$
($w\in\Sym_n$) cover $X$. Since
\[
\theta^{-1}(wU^-B/B)\cong wU^-\times(B/T),
\]
the inverse image of each chart is affine. Thus $\theta$ is affine.

Put $\mathcal A_\theta=\theta_*\cO_{G/T}$ and
$\overline{\mathcal A}_\theta=\mathcal A_\theta/\cO_X$.
The adjunction map $\cO_X\to\mathcal A_\theta$ splits on each
chart by evaluation at the base point of $B/T$.
Hence for any quasi-coherent sheaf $\mathcal Q$, the sequence
\[
 0\longrightarrow\mathcal Q\xrightarrow{1\otimes-}
 \mathcal A_\theta\otimes_{\cO_X}\mathcal Q
 \longrightarrow\overline{\mathcal A}_\theta\otimes_{\cO_X}\mathcal Q\longrightarrow0
\]
is exact. Applying this construction successively to
$\mathcal Q=\overline{\mathcal A}_\theta^{\otimes p}\otimes\mathcal F$
and splicing the resulting sequences gives a resolution
\begin{equation}\label{eqn:acres}
 0\longrightarrow\mathcal F\longrightarrow\mathcal A_\theta\otimes\mathcal F
 \longrightarrow\mathcal A_\theta\otimes\overline{\mathcal A}_\theta\otimes\mathcal F
 \longrightarrow\mathcal A_\theta\otimes\overline{\mathcal A}_\theta^{\otimes2}\otimes\mathcal F
 \longrightarrow\cdots
\end{equation}
of quasi-coherent sheaves on $X$.

Each differential projects the first $\mathcal A_\theta$ factor
onto $\overline{\mathcal A}_\theta$ and inserts $1$ as the new
first factor. Write $\mathcal A^p(\mathcal F)$ for the term
$\mathcal A_\theta\otimes\overline{\mathcal A}_\theta^{\otimes p}\otimes\mathcal F$
($p\ge0$) in~\eqref{eqn:acres}. Since
$\mathcal A_\theta\otimes\mathcal Q=\theta_*\theta^*\mathcal Q$
and both $G/T$ and the morphism $\theta$ are affine, each such term
is acyclic for global sections. Thus the complex of global sections of~\eqref{eqn:acres},
\[
C_X^\bullet(\mathcal F)=\Gamma(X,\mathcal A^\bullet(\mathcal F)),
\]
computes $H^p(X,\mathcal F)$. If $\mathcal F$ is $G$-equivariant,
then this is a complex of rational $G$-modules
because $\theta$ is $G$-equivariant.

For an affine algebraic variety $W$, the same construction applies on $X\times W$ with
$\theta_W:=\theta\times\mathrm{id}_W:(G/T)\times W\to X\times W$.

Let $W$ be an algebraic variety and $\mathcal F^\bullet$ a bounded
complex of quasi-coherent $\cO_W$-modules. We resolve each term
functorially by $\Gamma(W,-)$-acyclic sheaves and take global
sections to obtain a double complex. We write $H^j(W,\mathcal F^\bullet)$
for the cohomology of its total complex in degree $j$.
For a single sheaf in degree $0$, this recovers ordinary sheaf cohomology.
The group $H^j(W,\mathcal F^\bullet)$ is naturally isomorphic to
$H^j(R\Gamma(W,\mathcal F^\bullet))$ and is independent of the choice of resolution~\cite[Chapter~$0_{\mathrm{III}}$, Proposition~(11.5.3) and Remark~(11.5.4)]{EGAIII-1}.

For a Zariski-closed subset $D\subset W$, we use injective resolutions
and take sections with support in $D$ in each term. We denote the
resulting cohomology groups by $H_D^j(W,\mathcal F^\bullet)$.

Since injective sheaves are flasque, restriction to $W\setminus D$
is surjective in each term, with kernel the sections supported in $D$.
Passing to total complexes and taking cohomology gives the
localization long exact sequence
\begin{equation}\label{eqn:localization}
 \cdots\to H_D^j(W,\mathcal F^\bullet)\to H^j(W,\mathcal F^\bullet)
 \to H^j(W\setminus D,\mathcal F^\bullet)\to H_D^{j+1}(W,\mathcal F^\bullet)\to\cdots
\end{equation}
(see~\cite[Expos\'e~I, Theorem~2.8 and Corollary~2.9]{SGAII05} for the case of a sheaf).

Suppose that $G$ acts algebraically on $W$, that $D$ is a $G$-stable closed subset, and that $\mathcal F^\bullet$ is a bounded complex of $G$-equivariant quasi-coherent $\cO_W$-modules. Then these cohomology groups are rational $G$-modules and the localization sequence is $G$-equivariant
(cf.~Kempf~\cite{Kem78} for the action on local cohomology).

\begin{lem}\label{lem:repco}
Let $C_0,\ldots,C_b$ be cochain complexes in an additive category.
Let $T$ be a complex with $T^i=\bigoplus_{r=0}^b C_r^i$.
Suppose that its differential has diagonal components $d_{C_r}$
and all other components go from $C_r$ to $C_s$ with $s<r$.
Given homotopy equivalences $j_r:D_r\to C_r$, there is a complex
homotopy equivalent to $T$ with terms $\bigoplus_{r=0}^b D_r^i$,
diagonal differential $d_{D_r}$, and all other components again strictly decreasing $r$.
\end{lem}

\begin{proof}
Let $T_{\le r}$ be the subcomplex on the first $r+1$ columns.
Write its differential on $T_{\le r-1}\oplus C_r$ as
\[
 (a,c)\longmapsto(d_{T_{\le r-1}}a+\delta_r c,d_{C_r}c),
 \qquad \delta_r:C_r^i\longrightarrow T_{\le r-1}^{i+1}.
\]
Since $d_{T_{\le r-1}}\delta_r+\delta_r d_{C_r}=0$, the map $\delta_r$
defines a chain map $u_r:C_r[-1]\to T_{\le r-1}$, where
$C_r[-1]^i=C_r^{i-1}$ and $d_{C_r[-1]}=-d_{C_r}$.
Thus $T_{\le r}=\operatorname{Cone}(u_r)$.

Starting with $T_{\le-1}=Q_{\le-1}=0$, suppose that
$p_{r-1}:T_{\le r-1}\to Q_{\le r-1}$ is a homotopy equivalence.
Put $Q_{\le r}=\operatorname{Cone}(p_{r-1}u_r j_r[-1])$.
The maps
\[
 T_{\le r}
 \xrightarrow{\,p_{r-1}\oplus 1\,}
 \operatorname{Cone}(p_{r-1}u_r)
 \xleftarrow{\,1\oplus j_r\,}
 Q_{\le r}
\]
are homotopy equivalences by comparison of the cone triangles.
Composing the first with a homotopy inverse of the second gives $p_r$.
The only new off-diagonal differential goes from $D_r$ to $Q_{\le r-1}$,
so $Q_{\le b}$ has the required form.
\end{proof}

\begin{lem}\label{lem:minimal}
Let $n>m$, $k>0$, $\la\in\Par_m^{(k)}$, and $\Psi=\Psi[\la,k+1]$.
The complex computing the derived global sections of $\mathcal K^\bullet_{\la,k}$
in~\eqref{eqn:Psi-Koszul} using~\eqref{eqn:acres} is homotopy equivalent
in $\C[\g]\gMod^G$ to a bounded complex with terms
\begin{equation}\label{eqn:Q}
 Q^i_{\la,k}=\bigoplus_{r\ge0}\mathsf q^r \C [\g] \otimes H^{i+r}(X,\mathcal E_r(\la,k))
\end{equation}
and differential components only from $r$ to $s<r$.
The complex $P^\bullet_{\la,k}=F^-(Q^\bullet_{\la,k})$ consists of finitely generated
projective $E_{m,n}$-modules and satisfies
$d(P^i_{\la,k})\subseteq (E_{m,n})_{>0}P^{i+1}_{\la,k}$.
\end{lem}

\begin{proof}
In the total complex obtained from~\eqref{eqn:acres}, column $-r$ has terms
$C_r^i=\mathsf q^r\C[\g]\otimes C_X^{i+r}(\mathcal E_r(\la,k))$.
By semisimplicity of rational $G$-modules, $C_X^\bullet(\mathcal E_r(\la,k))$ splits
$G$-equivariantly into its cohomology and a contractible summand.
Tensoring this splitting with $\mathsf q^r\C[\g]$ and placing the column in
total degrees gives a homotopy equivalence $H^\bullet(C_r)\to C_r$
in $\C[\g]\gMod^G$. Lemma~\ref{lem:repco} now gives~\eqref{eqn:Q}.
There are finitely many columns, and the cohomology of each bundle on $X$
is finite-dimensional and vanishes above $\dim X$.

By Lemma~\ref{lem:bwb} and $F^-(\C[\g]\otimes V_\nu^*)\cong E_{m,n}e_\nu$,
the terms of $P^\bullet_{\la,k}$ are finite sums of shifts of these projectives.
A differential component from $\mathsf q^r E_{m,n}e_\nu$ to $\mathsf q^s E_{m,n}e_\mu$
has internal degree zero, so its coefficient has degree $r-s>0$.
\end{proof}

\section{Geometric computation of the intersection pairing}

For the pairing, keep $n,m,k,\la,\Psi$ from the construction
of $P^\bullet_{\la,k}$ in Lemma~\ref{lem:minimal}. Choose also
$\mu\in\Par_m^{(k)}(n)$ and set $\Phi=\Psi[\mu,k]$.

We realize the pairing of $P^\bullet_{\la,k}$ with the right
Chen--Haiman module as $G$-invariant hypercohomology on a bundle over
$X\times X^\op$. Localizing along the inverse images of the
diagonal $G$-orbits reduces the calculation to the part of the
bundle over the open orbit. The pairing has one copy of $\C$
in cohomological and internal degree zero when $\la=\mu$, and vanishes
otherwise.

For the opposite Borel, define the bundle, its fiber, and the global sections by
\[
 T^*_\Phi X^\op=G\times^{B^-}\gn^-(\Phi),\qquad
 \gn^-(\Phi)=\{\xi^{\mathsf T}:\xi\in\gn(\Phi)\},\qquad
 \mathtt s_\mu^{(k),\op}=H^0(T^*_\Phi X^\op,\cO(\mu)).
\]
Here $\cO(\mu)$ is the pullback of the line bundle on $X^\op$ defined by the character $+\mu$ of $B^-$.
The map $(g,\xi)\mapsto(g^{-\mathsf T},\xi^{\mathsf T})$ identifies this setting with that of
the upper-triangular Borel. In particular, by Theorem~\ref{thm:Cat}\textup{(4)},
\begin{equation}\label{eqn:opp-vanish}
 H^{>0}(T^*_\Phi X^\op,\cO(\mu))=0.
\end{equation}
We use the right $A_m$-module $\ssc_\mu^{(k),\op}$ associated with
$\ssc_\mu^{(k)}$ as in Subsection~\ref{subsec:Amod}.

\begin{lem}\label{lem:FqQ}
For any closed $(B\times\Gm)$-stable subscheme $\gq\subset\g$ and any $\nu\in\Par_m(n)$, there is a natural isomorphism of graded left $A_m$-modules
\begin{equation}\label{eqn:FqQ}
 F^-\bigl(H^0(G\times^B\gq,\cO(\nu))\bigr)\cong Q_{\gq,\nu}.
\end{equation}
\end{lem}

\begin{proof}
For a closed $(B\times\Gm)$-stable subscheme $\gq\subset\g$, the map $G\times^B\gq\to\g$ is projective because it is the second projection from a closed subscheme of $X\times\g$. Thus the global sections below form a finitely generated $\C[\g]$-module.
\begin{align*}
 F^-\bigl(H^0(G\times^B \gq,\cO(\nu))\bigr) & = \hom_{\C[\g]\gmod^G}(\C[\g] \otimes ( V^* )^{\otimes m},H^0(G\times^B \gq,\cO(\nu)))\\
 &\cong \hom_G( ( V^* )^{\otimes m},H^0(G\times^B \gq,\cO(\nu))) \\
 & \cong \hom_B( ( V^* )^{\otimes m},\C_{-\nu} \otimes \C [\gq]) \cong \hom_B(\C_\nu,V^{\otimes m}\otimes\C[\gq]).
\end{align*}
The three isomorphisms follow, in order, from the free-module
adjunction, Frobenius reciprocity, and the
tensor--Hom adjunction.

The graded $A_m$-actions on the two sides come from $A_m\to E_{m,n}$
and Lemma~\ref{lem:apm}, respectively. We check that the composite
intertwines these actions.

Consider an element of $Q_{\gq,\nu}$ with value $f(\xi)$ at $\xi$.
The corresponding $G$-equivariant homomorphism sends
$\ell\in(V^*)^{\otimes m}$ to the section represented by
\[
 (g,\xi)\mapsto\ell(g^{\otimes m}f(\xi)).
\]
The inverse is given by evaluation at $g=1$. The action on $F^-$ is by precomposition
with the $\C[\g]$-linear dual of an element of $E_{m,n}$.
The universal matrix over the coefficient ring is pulled back along $[g,\xi]\mapsto g\xi g^{-1}$, so
$(g\xi g^{-1})^{(i)}g^{\otimes m}=g^{\otimes m}\xi^{(i)}$.
Thus $X_i$ acts by applying $\xi$ to the $i$-th tensor
component of $f(\xi)$, while $w\in\Sym_m$ permutes the tensor factors.
This proves $A_m$-linearity.
\end{proof}

\begin{lem}\label{lem:upper-left-block}
Let $\ell\ge n\ge1$, let $\Phi$ be a root ideal of size $\ell$, and let
$\Phi_{\le n}=\{\al_{ab}\in\Phi:b\le n\}$ be its restriction to size $n$.
For $\nu\in\Par_m(n)$, regard $\nu$ also as a weight at size $\ell$ by padding with zeros.
Let $p:\gn(\Phi)\to\gn(\Phi_{\le n})$ be the upper-left block projection
and let $\iota:V_n\hookrightarrow V_\ell$ be the standard inclusion.
Then pullback along $p$ and inclusion of tensor values give an isomorphism of graded $A_m$-modules
\[
 Q_{\gn(\Phi_{\le n}),\nu}\xrightarrow{\;\sim\;} Q_{\gn(\Phi),\nu},
 \qquad f\longmapsto \iota^{\otimes m}\circ f\circ p.
\]
\end{lem}

\begin{proof}
For a weight $\eta=\sum_{j=1}^{\ell}\eta_j\epsilon_j$, set
\[
 L_n(\eta)=\sum_{j>n}(j-n)\eta_j.
\]
This functional is nonnegative on the weight $\epsilon_j$ of each basis vector $e_j$
and on the weight $\epsilon_b-\epsilon_a$ of each coordinate $\xi_{ab}$ with $\al_{ab}\in\Phi$.
It is strictly positive on $e_j$ if $j>n$, and on $\xi_{ab}$ if $b>n$.
Since $L_n(\nu)=0$, every basis monomial of weight $\nu$ in
$V_\ell^{\otimes m}\otimes\C[\gn(\Phi)]$ uses only tensor and coordinate indices at most $n$.
Thus $\iota^{\otimes m}\otimes p^*$ identifies the weight-$\nu$ spaces.

The block projection $B_\ell\to B_n$ is surjective and intertwines conjugation on the fibers.
The action on $\iota(V_n)$ and the character $\nu$ both factor through this projection.
Hence the identification of weight spaces restricts to the $B$-equivariant maps defining $Q$.
For $\xi\in\gn(\Phi)$ we have $\xi\iota=\iota p(\xi)$, which gives compatibility with each $X_i$
by Lemma~\ref{lem:apm}. The map also commutes with tensor permutations and preserves polynomial degree.
\end{proof}

\begin{lem}\label{lem:nilmod}
Let $n>m>0$, let $\Theta$ be any root ideal of size $n$, and let $\nu\in\Par_m(n)$.
There are natural isomorphisms of graded left $A_m$-modules
\[
 \SW\bigl(H^0(\sX_\Theta,\cO(\nu))\bigr)
 \cong Q_{\gn(\Theta),\nu}
 \cong F^-\bigl(H^0(T^*_\Theta X,\cO(\nu))\bigr).
\]
These modules are finitely generated over $A_m$, and $J_{>0}$ acts by zero
under the $E_{m,\infty}$-action induced from the rightmost term.
\end{lem}

\begin{proof}
Lemma~\ref{lem:FqQ} gives the second isomorphism.
Since $T^*_\Theta X\to\g$ is projective, $H^0(T^*_\Theta X,\cO(\nu))$
is finitely generated over $\C[\g]$. Thus $Q_{\gn(\Theta),\nu}$ is finitely
generated over $E_{m,n}$ by Lemma~\ref{eqn:Fex}.
By Corollary~\ref{cor:invariant}, $u_j$ acts by multiplication by
$\Tr((g\xi g^{-1})^j)=0$ for $\xi\in\gn(\Theta)$ and $j>0$.
Thus the action factors through $\overline E_{m,n}$, a quotient of $A_m$
by Lemma~\ref{lem:asa}, proving finite generation over $A_m$.

Restriction to the dense open subset $T^*_\Theta X$ is injective on global sections.
By \eqref{eqn:HPtrunc} in Theorem~\ref{thm:Cat}\textup{(4)}, restriction identifies
$H^0(\sX_\Theta,\cO(\nu))$ with the polynomial part of $H^0(T^*_\Theta X,\cO(\nu))$.
This identification is $\g[z]$-linear by Theorem~\ref{thm:ce}\textup{(1)}.
By Lemma~\ref{lem:apm}\textup{(3)}, this part is $\WS(Q_{\gn(\Theta),\nu})$.
Applying $\SW$ and using Theorem~\ref{thm:FKM} gives the first isomorphism.
\end{proof}

\begin{lem}\label{lem:opp-slots}
For $\mu\in\Par_m^{(k)}$, we have
$\ssc_\mu^{(k),\op} \cong F^+(\mathtt s_\mu^{(k),\op})$
as right $A_m$-modules. For $n>m$, restrict the right $E_{m,n}$-action
along the surjection $\Xi_n$ of Corollary~\ref{cor:invariant}.
Under the above identification, the resulting $E_{m,\infty}$-action
extends the given right $A_m$-action, and $J_{>0}$ acts by zero.
\end{lem}

\begin{proof}
For $\Phi=\Psi[\mu,k]$, Lemma~\ref{lem:nilmod} and the definition
of the Chen--Haiman module give
\[
 F^-\bigl(H^0(T^*_\Phi X,\cO(\mu))\bigr)
 \cong Q_{\gn(\Phi),\mu}\cong\SW(\sk_\mu)\cong\ssc_\mu^{(k)}.
\]
The identification by transposition above exchanges $\C[\g]\otimes(V^*)^{\otimes m}$
and $\C[\g]\otimes V^{\otimes m}$.
The dual of $\xi$ and the assignment $\xi\mapsto \xi^{\mathsf T}$ cancel each other,
and the dual of a permutation is its inverse. Thus the left action of $X_i$ corresponds to the right
action of $X_i$, and the left action of $w$ corresponds to the right action of $w^{-1}$, proving the first assertion.

By Lemma~\ref{lem:upper-left-block}, $Q_{\gn(\Phi),\mu}$ is identified as a graded
$A_m$-module with the polynomial-map model for $\Psi[\mu,k]$ at size $m$,
since the defining root inequalities restrict to those at size $m$.
This identifies the $A_m$-actions at all sizes $n>m$.
Since transposition preserves the traces, $J_{>0}$ also acts by zero on the right
by Lemma~\ref{lem:nilmod}. This proves compatibility with the right
$E_{m,\infty}=A_m\otimes J$-action.
\end{proof}
Let $\mathsf{pr}_2:X\times T^*_\Phi X^\op\to T^*_\Phi X^\op$
be the second projection and set
\[
 \widetilde{\mathsf{pr}}_1:X\times T^*_\Phi X^\op\longrightarrow X\times\g,\qquad
 (x,[g,\xi])\longmapsto (x,g\xi g^{-1}).
\]
The map $[g,\xi]\mapsto g\xi g^{-1}$ is projective because it is the second projection from a closed subbundle of $X^\op\times\g$.
Thus $\mathtt s_\mu^{(k),\op}$ is a finitely generated $\C[\g]$-module.

\begin{prop}\label{prop:pair}
Let $n > m$ and $\la,\mu \in \Par_m^{(k)}(n)$, and set
\[
 \mathcal D^\bullet_{\la,k}
 :=
 \widetilde{\mathsf{pr}}_1^*\mathcal K^\bullet_{\la,k}
 \otimes_{\cO_{X\times T^*_\Phi X^\op}}
 \mathsf{pr}_2^*\cO_{T^*_\Phi X^\op}(\mu).
\]
Then there is an isomorphism preserving the internal degree
\begin{equation}
 H^j(\ssc_\mu^{(k),\op}\otimes_{E_{m,n}}P^\bullet_{\la,k})
 \cong
 H^j(X\times T^*_\Phi X^\op,\mathcal D^\bullet_{\la,k})^G\label{eqn:tor-geom}
\end{equation}
where $\ssc_\mu^{(k),\op}$ is regarded as a right $E_{m,n}$-module through the isomorphism in
Lemma~\ref{lem:opp-slots}.
\end{prop}

\begin{proof}
Set $M_0=\C[\g]\otimes(V^*)^{\otimes m}$.
The right $E_{m,n}$-module $F^+(\mathtt s_\mu^{(k),\op})$ can be identified with
$(\mathtt s_\mu^{(k),\op}\otimes_{\C[\g]} M_0)^G$.

\begin{claim}\label{clm:isoms}
If $M\in\C[\g]\gmod^G$ is a direct summand of a finite direct sum of grading shifts of $M_0$,
evaluation gives a natural isomorphism
\[
 F^+(\mathtt s_\mu^{(k),\op})\otimes_{E_{m,n}} F^-(M)
 \xrightarrow{\;\sim\;}(\mathtt s_\mu^{(k),\op}\otimes_{\C[\g]} M)^G,
 \qquad v\otimes f\longmapsto(1\otimes f)(v).
\]
\end{claim}

\begin{proof}[Proof of Claim~\ref{clm:isoms}]
Since $E_{m,n}\cong\cend_{\C[\g]\gmod^G}(M_0)^\op$, evaluation is balanced
over $E_{m,n}$. For $M=M_0$ it is the canonical isomorphism obtained by
tensoring the right module with the regular left module.
Naturality and additivity extend the isomorphism to shifts, finite direct sums,
and direct summands.
\end{proof}

We return to the proof of Proposition~\ref{prop:pair}.
By \eqref{eqn:Q}, Lemma~\ref{lem:bwb}, and Schur--Weyl duality,
each $Q^i_{\la,k}$ satisfies the hypothesis of the claim.
Applying the claim termwise and using Lemma~\ref{lem:opp-slots}
gives an isomorphism of complexes
\[
 \ssc_\mu^{(k),\op}\otimes_{E_{m,n}}P^\bullet_{\la,k}
 \cong(\mathtt s_\mu^{(k),\op}\otimes_{\C[\g]} Q^\bullet_{\la,k})^G.
\]

Next, on $X\times T^*_\Phi X^\op$, apply \eqref{eqn:acres} to the first factor. The terms of the resolution of
\[
 \mathcal D^{-r}_{\la,k}
 =\mathsf q^r\mathcal E_r(\la,k)
 \boxtimes\cO_{T^*_\Phi X^\op}(\mu)
\]
are $\mathsf q^r\mathcal A^p(\mathcal E_r(\la,k))\boxtimes\cO_{T^*_\Phi X^\op}(\mu)$.
Both factors have vanishing higher cohomology. For the first this
follows from the acyclicity of the terms in~\eqref{eqn:acres},
and for the second from~\eqref{eqn:opp-vanish}.
Thus, by the K\"unneth formula, the higher cohomology of the external product also vanishes, and its global sections are
\[
 \mathsf q^r C_X^p(\mathcal E_r(\la,k))
 \otimes_{\C}\mathtt s_\mu^{(k),\op}
\cong
\mathtt s_\mu^{(k),\op} \otimes_{\C[\g]}
 \left(\mathsf q^r C_X^p(\mathcal E_r(\la,k))
 \otimes_\C\C[\g]\right).
\]

Pullback by $\widetilde{\mathsf{pr}}_1$ carries multiplication by $f\in\C[\g]$ in the Koszul differential
to multiplication by $f(g\xi g^{-1})$.
Thus the isomorphism above also commutes with the Koszul differential.

It follows that the total complex of global sections agrees with the tensor product over $\C[\g]$
of the complex of global sections used in Lemma~\ref{lem:minimal} with $\mathtt s_\mu^{(k),\op}$.
The replacement in Lemma~\ref{lem:minimal} is a $\C[\g]$-linear and $G$-equivariant chain homotopy equivalence,
so it is preserved by taking the tensor product over $\C[\g]$ with $\mathtt s_\mu^{(k),\op}$.
Finally, the assertion follows from the exactness of taking $G$-invariants.
\end{proof}

\subsection{A lemma on record positions}
In the proof of Proposition~\ref{prop:bruhat}, we will use the
following lemma to find a coordinate in which every weight in
Claim~\ref{clm:ith} is strictly negative.

Recall that $\la, \mu \in \Par^{(k)}_m$. Define the two sequences
\begin{equation}
a_i=h(i)=i+k+1-\la_i, \qquad b_i=i+k+1-\mu_i \qquad (i\ge1),\label{eqn:ab-bounce}
\end{equation}
by padding the partitions with zeros. For $w\in\Sym_n$, extend $w^{-1}$ by the identity beyond $n$ and define
\[
\mathtt I (x)=\max_{j\le x}w^{-1}(j)\qquad(x\ge1).
\]
The function $\mathtt I$ depends on $w \in \Sym_n$, but below we use it only when $w$ is fixed.
The sequences $a_i,b_i$ are strictly increasing, $a_i,b_i>i$, and $\sum_{i\ge1}(a_i-b_i)=0$.
We have $\mathtt I(x)\ge x$, and $\mathtt I(x)=x$ for $x\ge n$.
We call $i$ a record if $w^{-1}(i)=\mathtt I(i)$.
\begin{lem}\label{lem:record}
If $w\ne\mathrm{id}$ or $\la\ne\mu$, then for some $i\le n$ we have
\[
 j=w^{-1}(i)=\mathtt I(i),\qquad \mathtt I(a_i)<b_j.
\]
\end{lem}

\begin{proof}
We prove the contrapositive. Suppose that
$b_{w^{-1}(i)}\le\mathtt I(a_i)$ for every record $i\le n$.
For $i>n$, we have $w^{-1}(i)=i$ and $a_i=b_i=\mathtt I(a_i)$, so the inequality holds with equality.
For any $s$, we can choose a record $i\le s$ attaining $\mathtt I(s)$, so $b_{\mathtt I(s)}\le \mathtt I(a_s)$.
Since $b_i-i$ is nondecreasing, we have
\[
 b_s-s\le b_{\mathtt I(s)}-\mathtt I(s)\le \mathtt I(a_s)-\mathtt I(s).
\]
The difference $\mathtt I(x)-x$ is nonnegative and is zero for $x\ge n$.
Since the $a_s$ are distinct positive integers,
$\sum_s (\mathtt I(a_s)-a_s)\le\sum_s(\mathtt I(s)-s)$. Thus
\[
 \sum_{s\ge1}\bigl(\mathtt I(a_s)-\mathtt I(s)-(b_s-s)\bigr)
 \le\sum_{s\ge1}(a_s-b_s)=0.
\]
The left-hand side is a finite sum of nonnegative terms. Thus $b_{\mathtt I(s)}=\mathtt I(a_s)$ for every $s$.
Suppose there is a largest $r<n$ with $\mathtt I(r)=\mathtt I(r+1)$.
Then $\mathtt I(a_r)=b_{\mathtt I(r)} = b_{\mathtt I(r+1)}=\mathtt I(a_{r+1})$.
Since $a_{r+1}>a_r\ge r+1$ and $\mathtt I$ is strictly increasing from $r+1$ onward, this is a contradiction.
Therefore $\mathtt I$ is strictly increasing at every position, which gives $w=\mathrm{id}$.
The equality above then gives $a_s=b_s$ and $\la=\mu$.
\end{proof}

\subsection{Diagonal \texorpdfstring{$G$}{G}-orbits and vanishing}
Let $\mathsf{pr}:X\times T^*_\Phi X^\op\to X\times X^\op$ be
the vector bundle projection. For $w\in\Sym_n$, write $Z_w$ for
the diagonal $G$-orbit of $(B,wB^-)$ in the base and $H_w$ for
the stabilizer of this point. The inverse image of $Z_w$ is the
stratum
\[
 \mathcal O_w:=\mathsf{pr}^{-1}(Z_w)
 \cong G\times^{H_w}\gn^-_w(\Phi),\qquad
 H_w=B\cap wB^-w^{-1},\quad
 \gn^-_w(\Phi)=\operatorname{Ad}(w)\gn^-(\Phi).
\]

The following is obtained from \cite[Theorem~3.1.9]{CG97} by twisting the second $B$ to $B^- = w_0 B w_0$.

\begin{lem}[Bruhat decomposition]\label{lem:diagonal-orbits}
The following hold.
\begin{enumerate}
\item $X\times X^\op=\bigsqcup_{w\in\Sym_n} Z_w$, and $Z_{\mathrm{id}}$ is the open orbit.
\item The closure of each $Z_w$ is a union of $G$-orbits.
\end{enumerate}
\end{lem}

Order the permutations $w_1,\ldots,w_\ell$ so that
$D_s:=\bigcup_{t\le s}Z_{w_t}$ is closed for each $s$
(see~\cite[Page~372]{CG97}). Then $w_\ell=\mathrm{id}$.
Set $D_0=\varnothing$ and, for $1\le s\le\ell$, write
\[
 \mathcal U_s=\mathsf{pr}^{-1}((X\times X^\op)\setminus D_{s-1}),
 \qquad \mathcal O_s=\mathcal O_{w_s}=\mathsf{pr}^{-1}(Z_{w_s}).
\]
We abbreviate $H_{w_s}$ and $\gn^-_{w_s}(\Phi)$ to $H_s$ and
$\gn^-_s(\Phi)$, respectively. In particular,
$H_\ell=H_{\mathrm{id}}=T$.

Then $\mathcal O_s\hookrightarrow\mathcal U_s$ is a regular closed immersion of smooth varieties,
and its normal bundle $N_s$ is the pullback of the normal bundle of the orbit in the base.
The cokernel of the diagonal tangent map at the base point is isomorphic to
$\g/(\gb+\operatorname{Ad}(w_s)\operatorname{Lie}(B^-))$, so the weights of the normal bundle are
\[
 w_s\Delta^+\cap(-\Delta^+).
\]
The roots of the unipotent radical of $H_s =H_{w_s}=T\ltimes U_s$ are the negatives of these weights.

\begin{lem}\label{lem:local-koszul}
Let $\mathcal I_s$ and $d_s$ be the ideal and codimension of the immersion $i_s:\mathcal O_s\hookrightarrow\mathcal U_s$. For $c \ge1$, set
\[
 F_c^a=\mathcal Ext_{\mathcal U_s}^{d_s}
       (\cO_{\mathcal U_s}/\mathcal I_s^c,\mathcal D^a_{\la,k}),\qquad F_0^a=0.
\]
These form a complex $F_c^\bullet$, and we obtain the short exact sequence
\begin{equation}\label{eqn:local}
 0\longrightarrow F_{c-1}^\bullet\longrightarrow F_c^\bullet
 \longrightarrow(i_s)_*
 \bigl(\mathcal D^\bullet_{\la,k}|_{\mathcal O_s}
           \otimes\det N_s\otimes\operatorname{Sym}^{c-1}N_s\bigr)
 \longrightarrow0 .
\end{equation}
The cohomology with supports can also be computed using the direct limit of these complexes as
\[
 H^j_{\mathcal O_s}(\mathcal U_s,\mathcal D^\bullet_{\la,k})
 \cong H^{j-d_s}\bigl(\mathcal U_s,\varinjlim_c F_c^\bullet\bigr).
\]
\end{lem}

\begin{proof}
For a locally free sheaf $E$, the local Koszul resolution gives
\[
 \mathcal Ext^j_{\mathcal U_s}((i_s)_*V,E)
 \cong
 \begin{cases}
 (i_s)_*(V^*\otimes E|_{\mathcal O_s}\otimes\det N_s), & j=d_s,\\
 0,&j\ne d_s
 \end{cases}
\]
where $V$ is a locally free sheaf on $\mathcal O_s$.
The surjection $\cO/\mathcal I_s^c\to\cO/\mathcal I_s^{c-1}$ has kernel
$\mathcal I_s^{c-1}/\mathcal I_s^c=(i_s)_*\operatorname{Sym}^{c-1}N_s^*$.
The long exact sequence of sheaf Ext associated with this short exact
sequence shows by induction on $c$ that
$\mathcal Ext^j(\cO/\mathcal I_s^c,E)$ vanishes unless $j=d_s$.

Apply this to each term of the Koszul complex. By functoriality, \eqref{eqn:local} is a short exact sequence of complexes,
and the differential on the quotient is the restriction of the Koszul differential.
For each term, the derived sheaf of sections with supports is concentrated in degree $d_s$, with sheaf
$\varinjlim_c F_c^a$ in that degree. Hence global cohomology with supports is
$H^{j-d_s}(\mathcal U_s,\varinjlim_c F_c^\bullet)$.
This isomorphism is obtained by applying the sheaf functor of sections with supports to each column
of a functorial injective resolution, replacing that column by its sole cohomology sheaf, and then taking derived global sections.
\end{proof}

\subsection{Invariant cohomology over a diagonal orbit}
We compute the $G$-invariant cohomology of the stratum
$\mathcal O_s$ over $Z_{w_s}$ using the fiber $\gn^-_s(\Phi)$
over $(B,w_sB^-)$.

\begin{lem}\label{lem:orbcoh}
Let $\mathcal V$ be a $G$-equivariant quasi-coherent sheaf on $\mathcal O_s$.
Then $H^j(\mathcal O_s,\mathcal V)^G$ is computed by a complex with terms
\begin{equation}\label{eqn:reg-coc}
 \left((\C[U_s]/\C1)^{\otimes p}\otimes
 \Gamma(\gn^-_s(\Phi),\mathcal V|_{\gn^-_s(\Phi)})\right)^T
 \qquad(p\ge0),
\end{equation}
whose differential is induced by the resolution in the proof.
The weights of the coordinate variables on $U_s$ are the weights of the normal bundle $N_s$.
For a bounded complex $\mathcal V^\bullet$ of such sheaves, applying \eqref{eqn:reg-coc}
to each term and taking the total complex computes $H^j(\mathcal O_s,\mathcal V^\bullet)^G$.
\end{lem}

\begin{proof}
Set $\widetilde{\mathcal O}_s=G\times^T\gn^-_s(\Phi)$ and consider
$q_s:\widetilde{\mathcal O}_s\to\mathcal O_s=G\times^{H_s}\gn^-_s(\Phi)$.
The source is affine because it is a vector bundle over the affine variety $G/T$.
Locally, $q_s$ is a projection with fiber $H_s/T\cong U_s$, where
$U_s=[B,B]\cap w_s B^-w_s^{-1}$ is a unipotent group.
Thus $q_s$ is affine.

Set $\mathcal A_s=(q_s)_*\cO_{\widetilde{\mathcal O}_s}$ and
$\overline{\mathcal A}_s=\mathcal A_s/\cO_{\mathcal O_s}$.
Since $q_s$ is locally a projection, the unit map $\cO_{\mathcal O_s}\to\mathcal A_s$ splits locally.
The construction of \eqref{eqn:acres} therefore gives a functorial resolution with $p$-th term
$\mathcal A_s\otimes\overline{\mathcal A}_s^{\otimes p}\otimes\mathcal V$.
By the projection formula this term is the pushforward of
$q_s^*(\overline{\mathcal A}_s^{\otimes p}\otimes\mathcal V)$ and is acyclic, since both
$q_s$ and its source are affine.

Restricting a $G$-invariant section on $\widetilde{\mathcal O}_s=G\times^T\gn^-_s(\Phi)$
to $\gn^-_s(\Phi)$ identifies it with a $T$-invariant section.
Over $\gn^-_s(\Phi)$ the fibration is $U_s\times\gn^-_s(\Phi)$, with $T$ acting on
$U_s$ by conjugation. Hence $\overline{\mathcal A}_s$ restricts to
$(\C[U_s]/\C1)\otimes\cO_{\gn^-_s(\Phi)}$ and the $G$-invariant global sections of the
$p$-th term identify with \eqref{eqn:reg-coc}.
The coordinate variables on $U_s$ have weights opposite to the roots of $U_s$.
By the normal-bundle calculation above, these are precisely the weights of $N_s$.
Exactness of taking $G$-invariants and functoriality of the resolution give the two cohomology assertions.
\end{proof}

\begin{lem}\label{lem:fibkos}
Let $w=w_s$. For $r\ge0$ there is an isomorphism of $T$-modules
\[
\begin{aligned}
&K_{s,r}:=H^{-r}\bigl(\Gamma(\gn^-_s(\Phi),\mathcal D^\bullet_{\la,k}|_{\gn^-_s(\Phi)})\bigr)\\
&\qquad\cong
 \C_{-\la+w\mu}\otimes
 \operatorname{Sym}\Bigl(\bigoplus_{\al\in w\Phi\setminus\Psi}\C_\al\Bigr)
 \otimes\bigwedge\nolimits^r
 \Bigl(\bigoplus_{\al\in\Psi\setminus w\Phi}\C_\al\Bigr).
\end{aligned}
\]
The line has internal degree zero, and the symmetric and exterior generators
have internal degree one.
\end{lem}

\begin{proof}
At $(B,wB^-)$ the two line bundles contribute the character $-\la+w\mu$.
The coordinate functions on $\gn^-_s(\Phi)$ have weights $w\Phi$.
For $\al_{ab}\in\Psi$ the Koszul differential sends $E_{ab}$ to
$\Tr(E_{ab}\xi)=\xi_{ba}$. The roots in $\Psi\cap w\Phi$ therefore give
distinct coordinate variables, which form a regular sequence.
Taking their Koszul homology removes these variables from the polynomial ring.
The differential vanishes on the remaining generators, giving the exterior factor.
\end{proof}

\begin{prop}\label{prop:bruhat}
If $w_s\ne\mathrm{id}$ or $\la\ne\mu$, then $H^j_{\mathcal O_s}(\mathcal U_s,\mathcal D^\bullet_{\la,k})^G=0$ for all $j$.
\end{prop}

\begin{proof}
Set $w=w_s$. By Lemma~\ref{lem:record}, choose a record $i$ such that
$\mathtt I(a_i)<b_j$, where $j=w^{-1}(i)=\mathtt I(i)$.

\begin{claim}\label{clm:ith}
Let $N=(N_s)_{(B,wB^-,0)}$. For $c\ge1$ and $p,r\ge0$, every $T$-weight of
\[
 (\C[U_s]/\C1)^{\otimes p}\otimes K_{s,r}
 \otimes\det N\otimes\operatorname{Sym}^{c-1}N
\]
has $i$-th component at most $-1$.
\end{claim}

\begin{proof}[Proof of Claim~\ref{clm:ith}]
We count the roots in row $i$ of $\Psi$ and $w\Phi$.
\[
 R_i=\{t:a_i<t\le n\},\qquad
 R_i^w=\{w(t):b_j\le t\le n\}.
\]
If $w(t)\le a_i$, then $t\le \mathtt I(a_i)<b_j$, so $R_i^w\subset R_i$. Moreover,
\begin{equation}\label{eqn:count}
 |R_i\setminus R_i^w|=\min(n,b_j-1)-\min(n,a_i)\le b_j-a_i-1.
\end{equation}

In Lemma~\ref{lem:fibkos}, the roots in $w\Phi$ with positive $i$-th component
are precisely the $\epsilon_i-\epsilon_t$ with $t\in R_i^w$.
Since $R_i^w\subset R_i$, the symmetric factor contributes at most zero
to the $i$-th component, and the exterior factor contributes at most $|R_i\setminus R_i^w|$.

Since $i$ is a record, $w^{-1}(t)<j$ for every $t<i$.
The weights of $N$ involving $\epsilon_i$ are therefore precisely
$\epsilon_t-\epsilon_i$ with $t>i$ and $w^{-1}(t)<j$.
There are $j-i$ such weights. Thus $\det N$ contributes $i-j$,
and neither $\operatorname{Sym}^{c-1}N$ nor $\C[U_s]/\C1$ contributes
a positive amount, by Lemma~\ref{lem:orbcoh}.
Adding the line character $-\la+w\mu$ and using~\eqref{eqn:ab-bounce}
and~\eqref{eqn:count}, we obtain the upper bound
\[
 |R_i\setminus R_i^w|+(i-j)+(\mu_j-\la_i)
 =|R_i\setminus R_i^w|+a_i-b_j\le -1. \qedhere
\]
\end{proof}

We return to the proof of Proposition~\ref{prop:bruhat}.
Apply Lemma~\ref{lem:orbcoh} to the complex on $\mathcal O_s$ occurring in the quotient of
\eqref{eqn:local}. Since $N_s$ is pulled back from the base, its restriction to
$\gn^-_s(\Phi)$ is the trivial bundle with fiber $N$.
Taking sections on this affine fiber, tensoring over $\C$, and taking $T$-invariants
are exact. Hence for each $p$ the cohomology in Koszul degree $-r$ is the
$T$-invariant part of the representation in Claim~\ref{clm:ith}.
This invariant subspace is zero because every weight has a strictly
negative $i$-th component.

Filter the total complex in Lemma~\ref{lem:orbcoh} by the resolution degree $p$.
Taking Koszul cohomology first gives $E_1^{p,-r}=0$ for all $p,r$.
Since $0\le r\le|\Psi|$, only finitely many values of $p$ occur
for each fixed total degree $p-r$.
Thus the spectral sequence converges, and the vanishing of its first page
implies that the total complex is acyclic. Since $i_s$ is a closed immersion, we obtain
\[
 H^j(\mathcal U_s,F_c^\bullet/F_{c-1}^\bullet)^G=0
 \qquad(c\ge1,\ j\in\Z).
\]
Taking $G$-invariants preserves the exactness of the long cohomology sequence
associated with~\eqref{eqn:local}. Starting with $F_0^\bullet=0$, we therefore obtain
$H^j(\mathcal U_s,F_c^\bullet)^G=0$ by induction on $c$.

The assertion follows because direct limits commute with the cohomology of quasi-coherent sheaves
on a quasi-compact separated space and with taking $G$-invariants.
\end{proof}

\begin{cor}\label{cor:pairresult}
Let $n>m>0$, $k>0$, and $\la,\mu\in\Par_m^{(k)}(n)$.
For every $j\in\Z$, we have
\begin{equation}\label{eqn:pairresult}
 H^j(\ssc^{(k),\op}_\mu\otimes_{E_{m,n}}P_{\la,k}^\bullet)
 \cong\C^{\delta_{j,0}\delta_{\la,\mu}}.
\end{equation}
The nonzero component on the right-hand side is in internal degree $0$.
\end{cor}

\begin{proof}
For $s<\ell$, Proposition~\ref{prop:bruhat} gives
$H^j_{\mathcal O_s}(\mathcal U_s,\mathcal D^\bullet_{\la,k})^G=0$
for all $j$. As $\mathcal U_{s+1}=\mathcal U_s\setminus\mathcal O_s$,
applying the exact functor of $G$-invariants to~\eqref{eqn:localization}
for $(W,D)=(\mathcal U_s,\mathcal O_s)$ gives
\[
 H^j(\mathcal U_s,\mathcal D^\bullet_{\la,k})^G
 \xrightarrow{\ \sim\ }
 H^j(\mathcal U_{s+1},\mathcal D^\bullet_{\la,k})^G
 \qquad(s<\ell).
\]
It remains to compute the invariant cohomology on
$\mathcal U_\ell=\mathcal O_\ell=\mathsf{pr}^{-1}(Z_{\mathrm{id}})$,
the inverse image of the open orbit. If $\la\ne\mu$,
Proposition~\ref{prop:bruhat} applies also to $s=\ell$ and gives zero,
since the support is now all of $\mathcal U_\ell$.

Suppose $\la=\mu$. Since $H_\ell=T$ and $U_\ell=\{1\}$,
only $p=0$ contributes in Lemma~\ref{lem:orbcoh}.
In Lemma~\ref{lem:fibkos} the line is trivial and
$\Psi=\Psi[\la,k+1]\subseteq\Psi[\la,k]=\Phi$, so only $r=0$
contributes. All symmetric generators have positive-root weights.
Thus the $T$-invariants consist of the constants in internal degree
zero. Proposition~\ref{prop:pair} now gives~\eqref{eqn:pairresult}.
\end{proof}

\section{The main theorem and its proof}\label{sec:main}

Fix positive integers $m,k$ and $\la\in\Par_m^{(k)}$. For each size
$n>m$, regard $\la$ as an element of $\Par_m^{(k)}(n)$ and set
$\Psi=\Psi[\la,k+1]$ at that size.

We first use the pairing in~\eqref{eqn:pairresult} to show that
$P^\bullet_{\la,k}$ is a minimal projective resolution of the
$F^-$-image of the global sections on $T^\perp_\Psi X$.
We then compare this image with $\mathsf S_\la^{(k)}\otimes J$.
For each fixed internal degree, the comparison identifies the
finite-size and stable bar complexes once $n$ is sufficiently large.
This gives the diagonal Ext pairing over $A_m$ and the vanishing
of Ext against the simple modules with $\nu_1>k$.

\begin{prop}\label{prop:vanish}
Let $n>m$, $k>0$, and $\la\in\Par_m^{(k)}(n)$. In the construction of Lemma~\ref{lem:minimal}, we have
\[
 P^i_{\la,k}=Q^i_{\la,k}=0\quad(i>0),\qquad
 P^0_{\la,k}=E_{m,n} e_\la,\qquad
 Q^0_{\la,k}=\C[\g]\otimes V_\la^*.
\]
In particular, substituting $i=j-r$ into \eqref{eqn:Q} gives
\begin{equation}\label{eqn:strong}
 H^j(X,\mathcal E_r (\la,k))=0\quad(r>0,\ j\ge r).
\end{equation}
Moreover, $H^{>0}(T^\perp_\Psi X,\cO(\la))=0$, and
$P^\bullet_{\la,k}$ is a minimal projective resolution of
$F^-(H^0(T^\perp_\Psi X,\cO(\la)))$ in $E_{m,n}\gmod$.
\end{prop}

\begin{proof}
The $r=0$ summand in~\eqref{eqn:Q} contributes one copy of
$\C[\g]\otimes V_\la^*$ to $Q^0_{\la,k}$ by the Borel--Weil theorem.
Thus $P^0_{\la,k}$ contains $E_{m,n}e_\la$.
Let $i\ge0$ be maximal with $P^i_{\la,k}\ne0$.

\begin{claim}\label{clm:hompair}
For each $\nu\in\Par_m^{(k)}$, the simple quotient of the right Chen--Haiman
module induces a graded surjection
\[
 H^i(\ssc_\nu^{(k),\op}\otimes_{E_{m,n}}P^\bullet_{\la,k})
 \twoheadrightarrow L_\nu^\op\otimes_{E_{m,n}}P^i_{\la,k}.
\]
\end{claim}

\begin{proof}[Proof of Claim~\ref{clm:hompair}]
By Lemma~\ref{lem:nilmod} and Lemma~\ref{lem:opp-slots}, the degree-zero
part of $\ssc_\nu^{(k),\op}$ consists of the constant maps with values in
$H_\nu$, with the right permutation action. Thus projection to degree zero gives
an $E_{m,n}$-linear surjection onto $L_\nu^\op$, since the module is nonnegatively graded.
Tensoring with $P^i_{\la,k}$ gives a surjection. By Lemma~\ref{lem:minimal}
the incoming differential maps to zero in the target, and the outgoing
differential is zero by maximality of $i$. This gives the asserted surjection.
\end{proof}

We return to the proof of Proposition~\ref{prop:vanish}.
By Lemmas~\ref{lem:bwb} and~\ref{lem:minimal}, $P^i_{\la,k}$ is a
direct sum of shifts of $E_{m,n}e_\tau$ with $\tau\in\Par_m^{(k)}$.
Since $\dim L_\nu^\op e_\tau=\delta_{\nu,\tau}$, the target of the
surjection counts the summands indexed by $\nu$ in each internal degree.
By~\eqref{eqn:pairresult} the source vanishes unless $i=0$ and $\nu=\la$,
when it is one-dimensional in internal degree zero. Hence $i=0$ and
$P^0_{\la,k}=E_{m,n}e_\la$.

Each irreducible constituent in~\eqref{eqn:Q} gives a nonzero projective summand
under $F^-$. Thus $Q^{>0}_{\la,k}=0$ and $Q^0_{\la,k}=\C[\g]\otimes V_\la^*$,
which gives~\eqref{eqn:strong}. The Koszul complex resolves the sheaf
$\cO_{T^\perp_\Psi X}(\la)$, so $Q^\bullet_{\la,k}$ has no negative cohomology.
It follows that higher sheaf cohomology vanishes and that $Q^\bullet_{\la,k}$
is a free resolution of the global sections. Exactness of $F^-$ and the
differential condition in Lemma~\ref{lem:minimal} give the minimal projective resolution.
\end{proof}

\begin{lem}\label{lem:trace}
Let $n>m$, $k>0$, and $\la\in\Par_m^{(k)}(n)$.
There is a natural surjection of graded $E_{m,\infty}$-modules
\[
 \mathsf S_\la^{(k)}\otimes J
 \longrightarrow
 F^-\bigl(H^0(T^\perp_\Psi X,\cO(\la))\bigr).
\]
If $d\ge0$ and $n\ge m+(k+2)d$, this map is an isomorphism in internal degrees $\le d$.
\end{lem}

\begin{proof}
By~\eqref{eqn:FqQ}, we identify the target with $Q_{\gn(\Psi)^\perp,\la}$.
Under the map in Corollary~\ref{cor:invariant}, $u_r$ acts by multiplication
by the restriction of $\Tr(\zeta^r)$ to $\gn(\Psi)^\perp$.
By Proposition~\ref{prop:vanish}, the target is generated over $E_{m,n}$
by its degree-zero part. Sending $v\in H_\la$ to the constant map with
value $v$ identifies this part with $H_\la\cong\hom_B(\C_\la,V_n^{\otimes m})$.
Since $\Xi_n$ is surjective, this identification induces a surjection
from $P_\la\otimes J$ onto the target.
By Lemma~\ref{lem:jump}(1), the kernel of $P_\la\to\mathsf S_\la^{(k)}$
maps to zero. The surjection therefore factors through
$\mathsf S_\la^{(k)}\otimes J$ as required.
In degree zero the resulting map identifies both sides with $H_\la$.

Let $d>0$, and write an element of internal degree $\le d$ in the kernel of the surjection as
$\sum_\alpha s_\alpha\otimes u^\alpha$. Here $u^\alpha=\prod_{r=1}^d u_r^{\alpha_r}$,
and we take a lift $p_\alpha\in P_\la$ of each $s_\alpha$ of degree $\le d-\sum_r r\alpha_r$.

Put $\ell=m+(k+1)d$, and let $\Psi_\ell=\Psi[\la,k+1]$ be the root ideal of size $\ell$.
The first $\ell$ coordinates suffice for the comparison in
Lemma~\ref{lem:jump}(2). We use $d$ additional coordinates to vary
the first $d$ traces independently.
Write $\zeta_\ell$ for the universal matrix over $R_{\Psi_\ell}=\C[\gn(\Psi_\ell)^\perp]$.
We have $n\ge\ell+d$. The upper-left block satisfies the column bounds at size $\ell$, and the remaining blocks have
only diagonal entries, so the matrix $\xi_n$ defined below belongs to
$R_{\Psi_\ell}[z_1,\ldots,z_d]\otimes_\C\gn(\Psi)^\perp$.
\begin{align}
 \xi_n &:= \zeta_\ell\oplus\diag(z_1,\ldots,z_d)\oplus 0, \notag\\
 T_r(z):=\Tr(\xi_n^r) &= \Tr(\zeta_\ell^r)+\sum_{j=1}^d z_j^r
 \qquad(1\le r\le d). \label{eqn:def-tr}
\end{align}
We have $H_\la\subset V_\ell^{\otimes m}$, and the restriction of $\xi_n$ to $V_\ell$ is $\zeta_\ell$.
The specialization of coefficient rings $\C[\gn(\Psi)^\perp]\to R_{\Psi_\ell}[z_1,\ldots,z_d]$
sends the universal matrix $\zeta$ to $\xi_n$.
Thus under this specialization $X_i$ acts by $\zeta_\ell$ on the $i$-th tensor component,
and $u_r$ acts by multiplication by $T_r(z)$ in \eqref{eqn:def-tr}.
Writing $\beta_{\zeta_\ell}$ for the map at size $\ell$ used in Lemma~\ref{lem:jump},
specializing the kernel element gives the identity in $R_{\Psi_\ell}[z_1,\ldots,z_d]\otimes_\C V_\ell^{\otimes m}$
\[
 \sum_\alpha \left(\prod_{r=1}^d T_r(z)^{\alpha_r}\right)\beta_{\zeta_\ell}(p_\alpha)=0.
\]

Let $K$ be the fraction field of $R_{\Psi_\ell}$. The Jacobian matrix of $(T_1,\ldots,T_d)$ with respect to $z$
is $(r z_j^{r-1})_{r,j=1}^d$, and its determinant is a nonzero constant multiple of the Vandermonde determinant.
Thus $T_1,\ldots,T_d$ are algebraically independent over $K$, so each coefficient
$\beta_{\zeta_\ell}(p_\alpha)$ is zero in $K\otimes_\C V_\ell^{\otimes m}$.
Since $R_{\Psi_\ell}\otimes_\C V_\ell^{\otimes m}$ is a free $R_{\Psi_\ell}$-module,
we have $\beta_{\zeta_\ell}(p_\alpha)=0$.
Applying Lemma~\ref{lem:jump}(2) at size $\ell$ gives $s_\alpha=0$ and proves injectivity in internal degrees $\le d$.
\end{proof}

Let $E$ be a $\C$-algebra, $N$ a right $E$-module, and $M$ a left $E$-module.
Applying $N\otimes_E-$ to the unnormalized bar resolution of $M$
(see~\cite[Section~8.6]{Wei94}) gives the two-sided bar complex
$B_\bullet(N,E,M)$, with
\[
 B_p(N,E,M)=N\otimes_\C E^{\otimes p}\otimes_\C M,
 \qquad H_p(B_\bullet(N,E,M))\cong\Tor_p^E(N,M).
\]
The differential is the alternating sum of the maps multiplying adjacent factors,
using the module actions at the two ends.

\begin{lem}\label{lem:bar-ideg}
Let $\varphi:E\to E'$ be a homomorphism of nonnegatively graded $\C$-algebras.
Let $N,N'$ be nonnegatively graded right modules and $M,M'$ nonnegatively graded left modules
over $E,E'$, respectively. Suppose the graded maps $f:N\to N'$ and $g:M\to M'$ respect the
module actions via $\varphi$. If for some $d\ge0$ the maps $\varphi,f,g$ are isomorphisms
in internal degrees $\le d$,
then the induced map of two-sided bar complexes is an isomorphism in internal degree $d$.
\end{lem}

\begin{proof}
In bar degree $p$, the chain group in internal degree $d$ is
\[
 B_p(N,E,M)_d
 =\bigoplus_{\substack{a_0,\ldots,a_{p+1}\ge0\\a_0+\cdots+a_{p+1}=d}}
 N_{a_0}\otimes_\C E_{a_1}\otimes_\C\cdots\otimes_\C E_{a_p}\otimes_\C M_{a_{p+1}}.
\]
Every $a_j$ is at most $d$, so $f\otimes\varphi^{\otimes p}\otimes g$ is an isomorphism
on this chain group. The bar differential preserves internal degree, and the map commutes
with the differential by compatibility with multiplication and the two module actions.
\end{proof}

\begin{thm}\label{thm:main}
Let $m,k>0$, $\la,\mu\in\Par_m^{(k)}$, and $i\ge0$.
For $\mathsf S_\la^{(k)}$ as defined in~\eqref{eqn:dSk-def}, we have
\[
 \ext^i_{A_m}(\mathsf S_\la^{(k)},(\ssc_\mu^{(k)})^\vee)
 \cong\C^{\delta_{i,0}\delta_{\la,\mu}}.
\]
The nonzero component on the right-hand side is in internal degree $0$. Moreover,
\[
\ext^\bullet_{A_m}(\mathsf S_\la^{(k)},L_\nu)=0 \qquad (\nu\in(\Par_m\setminus \Par_m^{(k)})).
\]
\end{thm}

\begin{proof}
Fix an internal degree $d\ge0$ and choose $n>m$ with $n\ge m+(k+2)d$.
We use the same comparison for the two right modules
\[
 N=\ssc_\mu^{(k),\op}
 \qquad\text{and}\qquad
 N=L_\nu^\op\quad(\nu_1>k).
\]
In the first case Lemma~\ref{lem:opp-slots} gives compatible actions of
$E_{m,n}$ and $E_{m,\infty}$. In the second, both actions factor through
$\C\Sym_m$ in degree zero, on which $\Xi_n$ is the identity.

The right modules are nonnegatively graded by Lemma~\ref{lem:nilmod}
and the definition of $L_\nu$. The left modules in Lemma~\ref{lem:trace}
are nonnegatively graded by construction and~\eqref{eqn:FqQ}.
Apply Lemma~\ref{lem:bar-ideg} with the identity on $N$, the map
$\Xi_n$ of Corollary~\ref{cor:invariant} on the algebra factors, and the
surjection in Lemma~\ref{lem:trace} on the left module.
These maps are isomorphisms in degrees $\le d$.
Taking bar homology and using Proposition~\ref{prop:vanish} at size $n$ gives
\[
 \Tor_i^{A_m}(N,\mathsf S_\la^{(k)})_d
 \cong \Tor_i^{E_{m,\infty}}(N,\mathsf S_\la^{(k)}\otimes J)_d\cong H^{-i}(N\otimes_{E_{m,n}}P^\bullet_{\la,k})_d .
\]
Here the first isomorphism follows by extending a projective resolution
along $A_m\to E_{m,\infty}=A_m\otimes J$, which is free over $A_m$.

For $N=\ssc_\mu^{(k),\op}$, the last group is zero except for one copy of
$\C$ when $i=d=0$ and $\la=\mu$, by~\eqref{eqn:pairresult}.
For $N=L_\nu^\op$ with $\nu_1>k$, Lemmas~\ref{lem:bwb} and~\ref{lem:minimal}
show that each term of $P^\bullet_{\la,k}$ is a sum of shifts of
$E_{m,n}e_\tau$ with $\tau_1\le k$. Since $L_\nu^\op e_\tau=0$ for every such $\tau$,
the tensor product complex is zero term by term.

Since the bar complexes are nonnegatively graded, this accounts for every
internal degree. Both assertions follow from graded tensor--Hom duality
\[
 \Tor_i^{A_m}(N,\mathsf S_\la^{(k)})^\vee
 \cong\ext^i_{A_m}(\mathsf S_\la^{(k)},N^\vee)
\]
and $(L_\nu^\op)^\vee\cong L_\nu$.
\end{proof}

\section{$k$-Schur positivity of modules in $\mathcal M^{(k)}$}\label{sec:CH}

We combine the Ext pairing of Theorem~\ref{thm:main} with the
filtered resolutions of Lemma~\ref{lem:fres}. This expresses the
$k$-Schur coefficients of graded characters in Chen's category as
graded dimensions of Hom spaces, up to explicit grading shifts.
Applying the character theorem to restricted and induced modules gives
positivity for coproducts and for products at levels $k$ and $\ell$.

For integers $m\ge0$ and $k>0$, let $\mathcal M^{(k)}_m$ be the
full subcategory of $A_m\gmod$ consisting of finite-dimensional
modules $M$ such that
\begin{equation}\label{eqn:kbddinA}
\ext^{\bullet}_{A_m}(M,L_{\la}) = 0 \quad \text{for all } \la \in \Par_m \setminus \Par^{(k)}_m .
\end{equation}
For the empty partition, put $\ssc^{(k)}_\varnothing=\C$ in degree zero
and $\ws_\varnothing^{(k)}=1$.

Given a decomposition $m=m_1+m_2$ with $m_1,m_2\in\Z_{\ge 0}$, we have a natural inclusion of algebras
\[
A_{m_1,m_2} \,:=\, A_{m_1}\boxtimes_\C A_{m_2} \hookrightarrow A_m .
\]
Let $\mathcal M^{(k)}_{m_1,m_2}$ be the full subcategory of
$A_{m_1,m_2}\gmod$ consisting of finite-dimensional modules $M$
whose restrictions to $A_{m_1}$ and $A_{m_2}$ both
satisfy~\eqref{eqn:kbddinA}. We use the induction functor
\[
\Ind_{m_1,m_2}^m : A_{m_1,m_2}\gmod \longrightarrow A_m\gmod,\qquad
M \longmapsto A_m \otimes_{A_{m_1,m_2}} M ,
\]
and the restriction functor
\[
\Res_{m_1,m_2}^m : A_m\gmod \longrightarrow A_{m_1,m_2}\gmod .
\]

Both $\mathcal M^{(k)}_m$ and $\mathcal M^{(k)}_{m_1,m_2}$ are extension-closed full subcategories of $A_m\gmod$ and $A_{m_1,m_2}\gmod$, respectively, and hence inherit exact structures from the ambient categories. We set
\[
\Par^{(k)}_{m_1,m_2} := \Par_{m_1}^{(k)} \times \Par_{m_2}^{(k)},
\qquad
\Par_{m_1,m_2} := \Par_{m_1} \times \Par_{m_2}.
\]
For $(\la^{(1)},\la^{(2)}) \in \Par^{(k)}_{m_1,m_2}$, we set
\[
\ssc^{(k)}_{\la^{(1)},\la^{(2)}} := \ssc^{(k)}_{\la^{(1)}} \boxtimes \ssc^{(k)}_{\la^{(2)}} \in A_{m_1,m_2}\gmod .
\]

\begin{prop}[Chen~{\cite[Lemma~5.1.5 and Proposition~5.1.7(3)]{Che10}}]\label{prop:ir}
Let $k,\ell,m \in \Z_{>0}$ and $m=m_1+m_2$ with $m_1,m_2 \in \Z_{\ge 0}$. Then
\begin{enumerate}
\item $\Res_{m_1,m_2}^m \bigl( \mathcal M^{(k)}_m \bigr) \subset \mathcal M^{(k)}_{m_1,m_2}$;
\item $\Ind_{m_1,m_2}^m \bigl( \mathcal M^{(k)}_{m_1} \boxtimes \mathcal M^{(\ell)}_{m_2} \bigr) \subset \mathcal M^{(k+\ell)}_m$.
\end{enumerate}
\end{prop}

\begin{lem}\label{lem:sorth}
Let $0\to K\to E\to C\to0$ be a short exact sequence of
finite-dimensional graded $A_m$-modules and let $\la\in\Par_m^{(k)}$.
If $\ext^{>0}_{A_m}(\mathsf S_\la^{(k)},K)=\ext^{>0}_{A_m}(\mathsf S_\la^{(k)},E)=0$, then
$\ext^{>0}_{A_m}(\mathsf S_\la^{(k)},C)=0$ and $\hom_{A_m}(\mathsf S_\la^{(k)},-)$ is exact on this sequence.
\end{lem}

\begin{proof}
For $i>0$, $\ext^i_{A_m}(\mathsf S_\la^{(k)},C)$ lies between
$\ext^i_{A_m}(\mathsf S_\la^{(k)},E)=0$ and $\ext^{i+1}_{A_m}(\mathsf S_\la^{(k)},K)=0$.
The surjection on Hom follows from $\ext^1_{A_m}(\mathsf S_\la^{(k)},K)=0$.
\end{proof}

We define $\gch M$ for $M \in A_{m_1,m_2}\gmod$ as
\[
\gch M = \sum_{(\mu, \nu) \in \Par_{m_1,m_2}} \ws_{\mu} (X) \, \ws_{\nu}(Y) \cdot \gdim \hom_{A_{m_1,m_2}} ( P_{\mu} \boxtimes P_{\nu}, M ) \in {\bm \La}_q \otimes_{\Q(\!(q)\!)} {\bm \La}_q,
\]
where we set, for $(\la^{(1)},\la^{(2)}) \in \Par_{m_1,m_2}$,
\[
\ws_{\la^{(1)}} (X) := \ws_{\la^{(1)}} \otimes 1, \ \ws_{\la^{(2)}}(Y) := 1 \otimes \ws_{\la^{(2)}} \in {\bm \La}_q \otimes_{\Q(\!(q)\!)} {\bm \La}_q.
\]
We use the same alphabet convention for $k$-Schur functions.

The next theorem gives the graded character statements corresponding
to Chen's conjectures~\cite[Conjectures~5.1.2 and~5.1.6]{Che10}.
We apply it in Corollaries~\ref{cor:muco} and~\ref{cor:rMac}.

\begin{thm}\label{thm:str}
Let $k,m \in \Z_{>0}$ and write $m=m_1+m_2$ with $m_1,m_2 \in \Z_{\ge 0}$. Then
\begin{enumerate}
\item For each $\la \in \Par^{(k)}_m$, we have $\ssc^{(k)}_\la \in \mathcal M^{(k)}_m$. For each $(\la^{(1)},\la^{(2)}) \in \Par^{(k)}_{m_1,m_2}$, we have $\ssc^{(k)}_{\la^{(1)},\la^{(2)}} \in \mathcal M^{(k)}_{m_1,m_2}$.
\item For every $M \in \mathcal M^{(k)}_m$, we have
\begin{equation}
\gch M \in \sum_{\la \in \Par_m^{(k)}} \Z_{\ge 0} [q^{\pm 1}] \cdot \ws^{(k)}_\la.\label{eqn:gchpos}
\end{equation}
\item For every $M \in \mathcal M^{(k)}_{m_1,m_2}$, we have
\[
\gch M \in \sum_{(\la^{(1)},\la^{(2)}) \in \Par^{(k)}_{m_1,m_2}} \Z_{\ge 0} [q^{\pm 1}] \cdot \ws^{(k)}_{\la^{(1)}} (X) \, \ws^{(k)}_{\la^{(2)}}(Y).
\]
\end{enumerate}
In (2) and (3), if $M$ is concentrated in nonnegative degrees,
the coefficients lie in $\Z_{\ge0}[q]$.
\end{thm}

\begin{proof}
The one-factor assertion in~\textup{(1)} is~\cite[Theorem~11.2(1)]{Kat25av4}.
Restricting an exterior tensor product to either factor gives a
finite direct sum of degree shifts of its module on that factor,
which proves the two-factor assertion.

For~\textup{(2)}, apply the exact sign twist to the filtered resolution
of Lemma~\ref{lem:fres} to obtain
\[
 0\longrightarrow Q_r^{\circledast}\longrightarrow\cdots
 \longrightarrow Q_1^{\circledast}\longrightarrow Q_0^{\circledast}
 \longrightarrow M^{\circledast}\longrightarrow 0 .
\]
By Corollary~\ref{cor:kdual}, the filtration factors of each
$Q_j^{\circledast}$ are of the form $\mathsf q^a(\ssc_\la^{(k)})^\vee$ ($\la\in\Par_m^{(k)}$).
By Theorem~\ref{thm:main}, for each $\mu\in\Par_m^{(k)}$,
$\ext^{>0}_{A_m}(\mathsf S_\mu^{(k)},-)$ vanishes on each factor, and
the graded Hom dimension is $\delta_{\mu,\la}q^a$.
The long exact sequence thus gives higher Ext vanishing for every
$Q_j^{\circledast}$ and makes graded Hom additive on its filtration.
Apply Lemma~\ref{lem:sorth} to successive cokernels from left to right.
Thus $\hom_{A_m}(\mathsf S_\mu^{(k)},-)$ preserves the exactness of the
displayed resolution, and we obtain
\begin{equation}\label{eqn:twisted-acyclic}
 \ext^{>0}_{A_m}(\mathsf S_\mu^{(k)},M^{\circledast})=0
 \qquad(\mu\in\Par_m^{(k)},\ M\in\mathcal M_m^{(k)}).
\end{equation}
We expand the graded character of each $Q_j^{\circledast}$ using its
filtration and take the alternating sum over $j$. For each $\la$,
exactness of graded Hom on this resolution identifies the alternating
sum of the graded multiplicities of $(\ssc_\la^{(k)})^\vee$ with the
graded dimension of $\hom_{A_m}(\mathsf S_\la^{(k)},M^{\circledast})$.
Thus we obtain
\begin{equation}\label{eqn:positivity-twist}
 \gch(M^{\circledast})
 =\sum_{\la\in\Par_m^{(k)}}
   \gdim\hom_{A_m}(\mathsf S_\la^{(k)},M^{\circledast})\,
   \gch((\ssc_\la^{(k)})^\vee).
\end{equation}

Dualizing Corollary~\ref{cor:kdual} gives
$((\ssc_\la^{(k)})^\vee)^{\circledast}\cong
\mathsf q^{-d_k(\la)}\ssc_{\la^{\omega_k}}^{(k)}$.
Twisting back in~\eqref{eqn:positivity-twist} and using
Theorem~\ref{thm:ksch} and Corollary~\ref{cor:numeq} gives
\begin{equation}\label{eqn:one-factor-character}
 \gch M
 =\sum_{\la\in\Par_m^{(k)}}
   q^{-d_k(\la)}
   \gdim\hom_{A_m}(\mathsf S_\la^{(k)},M^{\circledast})\,
   \ws_{\la^{\omega_k}}^{(k)}.
\end{equation}
Since $k$-conjugation is an involution preserving $d_k$,
the coefficient of $\ws_\nu^{(k)}$ in~\eqref{eqn:one-factor-character}
is $q^{-d_k(\nu)}\,\gdim\hom_{A_m}(\mathsf S_{\nu^{\omega_k}}^{(k)},M^{\circledast})$.
This proves~\eqref{eqn:gchpos}.

For~\textup{(3)}, if either $m_i=0$, the result reduces to~\textup{(2)}.
Otherwise take $M\in\mathcal M_{m_1,m_2}^{(k)}$ and write $M^{\circledast_1}$
for the sign twist in the first factor alone. For ${\la^{(1)}}\in\Par_{m_1}^{(k)}$, put
\[
 N_{\la^{(1)}}=\hom_{A_{m_1}}(\mathsf S_{\la^{(1)}}^{(k)},M^{\circledast_1}),
\]
with $A_{m_2}$ acting on the target. We first show that
$N_{\la^{(1)}}\in\mathcal M_{m_2}^{(k)}$.

Take a finite resolution of $\mathsf S_{\la^{(1)}}^{(k)}$ by finitely generated
graded projectives over $A_{m_1}$, using Theorem~\ref{thm:gdimA}.
Applying $\hom_{A_{m_1}}(-,M^{\circledast_1})$ gives a bounded complex
with cohomology $N_{\la^{(1)}}$ in degree zero and no higher cohomology
by~\eqref{eqn:twisted-acyclic} for the first factor.
As an $A_{m_2}$-module, each term is a direct summand of a finite sum of
shifts of $M$, so it belongs to $\mathcal M_{m_2}^{(k)}$.
By the long exact Ext sequence, condition~\eqref{eqn:kbddinA} is preserved
under kernels of surjections between objects of this category.
Taking successive kernels from the right gives the assertion.

For ${\la^{(2)}}\in\Par_{m_2}$, the primitive idempotent $e_{\la^{(2)}}$ in the second
factor cuts out an $A_{m_1}$-direct summand $e_{\la^{(2)}} M$ of $M$.
Thus $e_{\la^{(2)}} M\in\mathcal M_{m_1}^{(k)}$, and
\[
 e_{\la^{(2)}} N_{\la^{(1)}}=\hom_{A_{m_1}}(\mathsf S_{\la^{(1)}}^{(k)},(e_{\la^{(2)}} M)^{\circledast}).
\]
Apply~\eqref{eqn:one-factor-character} to $e_{\la^{(2)}} M$, multiply by
$\ws_{\la^{(2)}}(Y)$, and sum over ${\la^{(2)}}$. This gives
\[
 \gch M=\sum_{{\la^{(1)}}\in\Par_{m_1}^{(k)}}
 q^{-d_k({\la^{(1)}})}\ws_{( {\la^{(1)}})^{\omega_k}}^{(k)}(X)\,\gch N_{\la^{(1)}}(Y).
\]
Applying~\textup{(2)} to each $N_{\la^{(1)}}$ proves~\textup{(3)}.

Finally, $\ws_\la^{(k)}=\gch\ssc_\la^{(k)}$ by Theorem~\ref{thm:ksch}
and Corollary~\ref{cor:numeq}. By Lemma~\ref{lem:nilmod}, this is
Schur-positive in $q$ with constant term $\ws_\la$, coming from the constant
maps into $H_\la$. Thus any negative power in a coefficient in~\textup{(2)}
or~\textup{(3)} would survive in $\gch M$, which is impossible for
nonnegatively graded $M$.
\end{proof}

\begin{cor}\label{cor:muco}
Let $k>0$ and $m\ge0$ be integers, and let $X$ and $Y$ be disjoint
alphabets.
\begin{enumerate}
\item For each $\la\in\Par_m^{(k)}$, we have
$\gch\ssc_\la^{(k)}=\ws_\la^{(k)}$, and the coproduct satisfies
\[
 \ws_\la^{(k)}(X+Y)
 \in\sum_{\substack{m_1+m_2=m\\
   \mu\in\Par_{m_1}^{(k)},\ \nu\in\Par_{m_2}^{(k)}}}
 \Z_{\ge0}[q]\,\ws_\mu^{(k)}(X)\,\ws_\nu^{(k)}(Y).
\]
Here $X+Y$ denotes the disjoint union of the two alphabets.
\item Fix $m_1,m_2\in\Z_{\ge0}$ with $m_1+m_2=m$ and an integer $\ell>0$.
For $\la^{(1)}\in\Par_{m_1}^{(k)}$ and $\la^{(2)}\in\Par_{m_2}^{(\ell)}$,
the product in the single alphabet $X$ satisfies
\[
 \ws_{\la^{(1)}}^{(k)}(X)\,\ws_{\la^{(2)}}^{(\ell)}(X)
 \in\sum_{\nu\in\Par_m^{(k+\ell)}}\Z_{\ge0}[q]\,\ws_\nu^{(k+\ell)}(X).
\]
\end{enumerate}
\end{cor}

\begin{proof}
The case $m=0$ is immediate. For $m>0$, the character identity follows
from Theorem~\ref{thm:ksch} and Corollary~\ref{cor:numeq}.
Under the Frobenius characteristic, restriction and induction give
the coproduct and product, respectively~\cite[Chapter~I, Section~7,
(7.3) and Example~26]{Mac95}, \cite[Sections~1.2--1.3]{Kat22b}. Thus
\[
 \ws_\la^{(k)}(X+Y)
 =\sum_{m_1+m_2=m}\gch\Res^m_{m_1,m_2}(\ssc_\la^{(k)}),
\]
and, for the fixed decomposition in~\textup{(2)},
\[
 \ws_{\la^{(1)}}^{(k)}(X)\,\ws_{\la^{(2)}}^{(\ell)}(X)
 =\gch\Ind^m_{m_1,m_2}
 \bigl(\ssc_{\la^{(1)}}^{(k)}\boxtimes\ssc_{\la^{(2)}}^{(\ell)}\bigr).
\]
By Theorem~\ref{thm:str}\textup{(1)} and Proposition~\ref{prop:ir},
the restrictions belong to $\mathcal M_{m_1,m_2}^{(k)}$ and the induced
module belongs to $\mathcal M_m^{(k+\ell)}$. Both operations preserve
nonnegative degrees, so Theorem~\ref{thm:str}\textup{(3)} and
\textup{(2)} give the two assertions, respectively.
\end{proof}

\begin{rem}
\begin{enumerate}
\item[$\textbf{(1)}$] The coproduct conjecture goes back to the work
of Lapointe, Lascoux, and Morse on tableau atoms~\cite{LLM03}.
For the product and coproduct conjectures for $k$-Schur functions,
see~\cite[Sections~4.8--4.9]{LLMSSZ}.
Corollary~\ref{cor:muco} proves both statements for the $k$-Schur
functions defined via $k$-split polynomials, strong tableaux, or
Catalan functions. These three definitions agree
by~\cite[Theorem~1.8]{BMPS2}.

\item[$\textbf{(2)}$] At $q=1$, Lam identified the $k$-Schur functions
with the Schubert classes in the homology of the affine Grassmannian
of $\mathrm{SL}_{k+1}$. For coproduct positivity at $q=1$,
see~\cite[Corollary~8.1]{Lam06}. The Peterson isomorphism relates the product at fixed $k$ in this homology ring to the quantum
cohomology of the flag variety~\cite{Pet97,LS10}.
The product in Corollary~\ref{cor:muco} takes levels $k$ and $\ell$
to level $k+\ell$.

\item[$\textbf{(3)}$] Chen deduced both positivity statements from
her conjectures on characters and filtrations
in~\cite[Proposition~5.1.7(2)--(3)]{Che10}.
Her results on restriction and induction (Proposition~\ref{prop:ir})
allow us to apply Theorem~\ref{thm:str} directly to the restricted
and induced modules, retaining the grading parameter in both cases.
For the product formula, see also~\cite[Theorem~D]{BGSX26}.
\end{enumerate}
\end{rem}

\section{$k$-Schur positivity of modified Macdonald polynomials}\label{sec:rMp}

Fix $m>0$. We recall the bigraded Garsia--Haiman module associated
with a partition $\la$ of $m$. For $k>0$ and $\la\in\Par_m^{(k)}$,
we apply Theorem~\ref{thm:str}(2) to each component of fixed
$X$-degree in the sign twist of this module. The $Y$-action makes
each component a graded $A_m$-module. In the resulting expansion,
$q$ records the $Y$-degree and $t$ the $X$-degree.

We give the algebra $B_m$ of Subsection~\ref{subsec:Amod} the bigrading
in which $X_i$ has degree $(1,0)$, $Y_i$ has degree $(0,1)$, and
every $w\in\Sym_m$ has degree $(0,0)$. We denote by
$\psi_X,\psi_Y:A_m\hookrightarrow B_m$ the embeddings that send
the polynomial generator $X_i$ of $A_m$ to $X_i$ and $Y_i$,
respectively. Both embeddings fix $\Sym_m$. For the corresponding
restrictions we use the $X$-degree and $Y$-degree, respectively,
as the internal grading.

For $\la\in\Par_m$, let $\mathsf{GH}_\la$ be the Garsia--Haiman
quotient ring of~\cite[Section~4.1]{Hai03}, with the class of $1$
in bidegree $(0,0)$. Haiman's variables $x$ and $y$ correspond
to our $Y$ and $X$, respectively.

\begin{thm}[Garsia--Haiman~\cite{GH93}, Haiman~\cite{Hai01,Hai03}, and {\cite[Theorem~11.7(2)--(4)]{Kat25av4}}]\label{thm:GH}
For each $\la\in\Par_m$, the bigraded $B_m$-module $\mathsf{GH}_\la$
is finite-dimensional and concentrated in nonnegative bidegrees.
It has the following properties.
\begin{enumerate}
\item As an ungraded $\Sym_m$-module, $\mathsf{GH}_\la\cong\C\Sym_m$.
\item Up to bidegree shifts, $\mathsf{GH}_\la$ has a unique simple
$B_m$-quotient isomorphic to $\mathsf{triv}$ and a unique simple
$B_m$-submodule isomorphic to $\mathsf{sgn}$.
\item $\ext^\bullet_{A_m}\bigl(\psi_X^*\mathsf{GH}_\la,L_\mu\bigr)=0$
for all $\mu\not\ge\la$.
\item $\ext^\bullet_{A_m}\bigl(\psi_Y^*(\mathsf{GH}_\la^{\circledast}),L_\mu\bigr)=0$
for all $\mu\not\le\la$.
\end{enumerate}
\end{thm}

\begin{proof}[Proof of \textup{(3)} and \textup{(4)}]
For each of the two restrictions, the equivariant Koszul resolution
and the semisimplicity of $\C\Sym_m$ show that the
total dimension of $\ext^i_{A_m}(-,L_\mu)$ equals the multiplicity of
$L_\mu$ in the $i$-th Tor group over the corresponding polynomial ring.
By~\cite[Proposition~5.4.2]{Hai03}, we have $\mu\ge\la'$ for every
$L_\mu$ occurring in
$\Tor_i^{\C[Y_1,\ldots,Y_m]}(\mathsf{GH}_\la,\C)$.
The sign twist conjugates the labels, so only $\mu\le\la$ occur
after twisting, which proves \textup{(4)}.
Interchanging $X$ and $Y$ takes $\mathsf{GH}_{\la'}$ to $\mathsf{GH}_\la$,
so the untwisted bound for $\la'$ gives \textup{(3)}.
\end{proof}

\begin{cor}[Schur positivity of modified Macdonald polynomials {\cite{Hai01}}]\label{cor:gh-character}
The bigraded Frobenius characteristic of $\mathsf{GH}_\la$,
with $q$ recording the $X$-degree and $t$ the $Y$-degree, is
\[
 \widetilde H_\la(q,t)
 =\sum_{\mu\in\Par_m}
  \left(\sum_{i,j\ge0}q^it^j
    \dim\Hom_{\Sym_m}(L_\mu,(\mathsf{GH}_\la)_{i,j})\right)\ws_\mu.
\]
\end{cor}

\begin{cor}[$k$-Schur positivity of modified Macdonald polynomials]\label{cor:rMac}
For $k>0$ and $\la\in\Par_m^{(k)}$, we have
\begin{equation}\label{eqn:refpos}
 \omega\widetilde H_\la(t,q)
 \in\sum_{\nu\in\Par_m^{(k)}}\Z_{\ge0}[q,t]\,\ws^{(k)}_\nu.
\end{equation}
Here $\omega$ is the involution sending $\ws_\mu$ to $\ws_{\mu'}$,
and $q$ is the grading parameter in Theorem~\ref{thm:ksch}.
\end{cor}

\begin{proof}
For $i\ge0$, let $M_{\la,i}=\bigoplus_{j\ge0}
(\mathsf{GH}_\la^{\circledast})_{i,j}$ be the component of
$\psi_Y^*(\mathsf{GH}_\la^{\circledast})$ of $X$-degree $i$, graded by $j$.
Since the $\Sym_m$-action and the $Y$-operators preserve the $X$-degree,
this component is a direct summand as a graded $A_m$-module.
If $\nu_1>k\ge\la_1$, then $\nu\not\le\la$.
The Ext vanishing in Theorem~\ref{thm:GH}(4) therefore gives
$M_{\la,i}\in\mathcal M_m^{(k)}$ for every $i$.

The sign twist conjugates the Schur labels and preserves the bidegrees.
Thus Corollary~\ref{cor:gh-character} gives
$\omega\widetilde H_\la(t,q)=\sum_{i\ge0}t^i\gch M_{\la,i}$.
Each $M_{\la,i}$ is concentrated in nonnegative degrees, so
Theorem~\ref{thm:str}(2) gives~\eqref{eqn:refpos} with coefficients
in $\Z_{\ge0}[q,t]$.
\end{proof}

\begin{rem}\label{rem:ksch}
\begin{enumerate}
\item[$\textbf{(1)}$] Macdonald conjectured the nonnegativity of the
Schur coefficients of the modified Macdonald polynomials~\cite{Mac88}.
Haiman established this positivity by realizing the polynomials as
bigraded Frobenius characteristics of Garsia--Haiman
modules~\cite{Hai01}. Lapointe, Lascoux, and Morse introduced
$k$-Schur functions in seeking a refinement of that positivity
statement~\cite{LLM03}.

Corollary~\ref{cor:rMac} proves $k$-Schur
positivity of modified Macdonald polynomials in Chen's
formulation~\cite{Che10}, with the $k$-Schur convention
of~\cite{LM03a,LM03b,Che10,LLMS,Lam06}.
Whether it also implies the original conjecture
of~\cite[Conjecture~8]{LLM03} depends on identifying the two families
of $k$-Schur functions. This identification remains open
(see~\cite{BMPS,BMPS2}).
\item[$\textbf{(2)}$] By the Haglund--Haiman--Loehr formula~\cite{HHL05},
Corollary~\ref{cor:rMac} would follow from positive expansions
of certain LLT polynomials in $k$-Schur functions.
Such positivity results were established for $k=2$ and $k=3$
in~\cite{Lee20,Mil19}.
\item[$\textbf{(3)}$] The Chen--Haiman character realizations and
filtered resolutions used here come from~\cite{Kat23a,Kat25av4}.
None of the results we use from~\cite{Kat25av4} depends on
Conjecture~10.1 of that paper.
In~\cite{Kat25av4}, we obtained Corollary~\ref{cor:rMac} for
$m\le19$ or $m\le2k$ using a stronger filtration statement in that
range. The graded Hom formula in the proof of Theorem~\ref{thm:str}
establishes the required character positivity for every $m$ and $k$.
\end{enumerate}
\end{rem}

\subsection*{Acknowledgement}
This work was supported in part by JSPS KAKENHI Grant Number JP24K21192.

\subsection*{Disclosure of AI assistance}
Building on earlier work~\cite{Kat23a,Kat25av4}, the author formulated the initial strategy for the proof. The author made extensive use of AI tools from the OpenAI ChatGPT~6 and Anthropic Fable~5 model families in developing this strategy and working out the proofs. The author also used AI tools to assist with the preparation and proofreading of the manuscript. The author has independently verified the mathematical content, including the proofs and references, and takes full responsibility for its correctness.

{\footnotesize
\bibliography{ref}
\bibliographystyle{plain}}

\end{document}